\documentclass{birkjour}
\renewcommand{\subjclassname}{Mathematics Subject Classification (2020)}
 \newtheorem{thm}{Theorem}[section]

 \newtheorem{prop}[thm]{Proposition}
 \theoremstyle{definition}
 \newtheorem{defn}[thm]{Definition}
 \theoremstyle{remark}
 \newtheorem{rem}[thm]{Remark}
 
 \numberwithin{equation}{section}

\usepackage{color}

\usepackage{hyperref}
\hypersetup{
    urlcolor=blue,
}

\numberwithin{equation}{section}

\newcommand{\N}{\mathbb{N}}

\newcommand{\R}{\mathbb{R}}

\newcommand{\C}{\mathbb{C}}

\newcommand\e{\mathrm{e}}
\newcommand\I{\mathrm{i}}

\newcommand\dom{\operatorname{dom}}

\DeclareMathOperator{\conv}{conv}
\newcommand\diag{{\mathrm{diag}}}

\newcommand\cT{\mathcal T}

\newcommand\cA{\mathcal A}
\newcommand\cB{\mathcal B}
\newcommand\cC{\mathcal C}
\newcommand\cD{\mathcal D}

\newcommand\cL{\mathcal L}
\newcommand\cM{\mathcal M}
\newcommand\cH{\mathcal H}

\newcommand \wt{\widetilde}

\newcommand\ov\overline
\newcommand\la{\lambda}

\newcommand\eps\varepsilon

\usepackage{physics}

\newcommand{\iu}{\mathrm{i}}
\usepackage{subcaption}

\begin{document}
%
%
%
%
%
%
%
%
%
\title[Holes in the quadratic numerical range (QNR)]
{Holes in the quadratic numerical range (QNR)}
\author[Maximilian Liechti]{Maximilian Liechti}
\address{%
 Mathematisches Institut\\
 Universit\"at Bern\\
 Alpeneggstr.\ 22\\
 3012 Bern\\
 Switzerland}
\email{maximilian.liechti@unibe.ch}
\author[Christiane Tretter]{Christiane Tretter}
\address{%
 Mathematisches Institut\\
 Universit\"at Bern\\
 Sidlerstr.\ 5\\
 3012 Bern\\
 Switzerland}
\email{tretter@math.unibe.ch}


\date{today}
\dedicatory{In grateful memory of Heinz Langer}

\begin{abstract}
In this paper we solve a longstanding conjecture on the quadratic numerical range (QNR) for a linear operator in a product Hilbert space $\cH\!=\!\cH_1\oplus\cH_2$. Unlike the numerical range, the QNR is~not convex; it may consist of two disjoint components which need not be convex either. An open question for more than 25 years was: can the QNR have holes? We show that the answer is yes, already in the matrix case.  More generally, we prove that the block numerical range (BNR) of a linear operator $\cA$ in a product Hilbert space $\cH\!=\!\cH_1\oplus \cdots \oplus \cH_n$ may have $\binom {n-1}2$ holes, so the number of holes may grow quadratically in $n$, even if all components of $\cH$ have dimension $2$. In addition, we prove that the number of holes can be increased for fixed $n$, e.g.\  for the case $n\!=\!3$ of the cubic numerical range (CNR) of
a linear operator $\cA$ in a product Hilbert space $\cH\!=\!\cH_1\oplus \cH_2 \oplus \cH_3$ we achieve $l\!-\!1$ holes if $\dim \cH\!=\!l \ge 5$ and infinitely many holes if  $\dim\cH\!=\!\infty$.
\end{abstract}

\maketitle

\section{Introduction}
The quadratic numerical range (QNR) was first introduced in \cite{MR1620503} by Heinz Langer and the second author for certain unbounded operator matrices,  further studied in \cite{MR1826651} together with Alexander Markus and Vladimir Matsaev for bounded operator matrices,  and  later comprehensively investigated in the monograph \cite{MR2463978} for both bounded and unbounded operator matrices. The QNR $W^2(\cA)$ is a generalization of the numerical range $W(\cA)$ for linear operators $\cA$ admitting an operator matrix representation in a product Hilbert space $\cH\!=\!\cH_1\oplus\cH_2$. While it is always contained in the numerical range, $W^2(\cA)\!\subset\!W(\cA):=\!\{(\cA x,x): x\!\in\!\dom\cA,\|x\|\!=\!1\}$, the QNR still has the spectral in\-clusion property $\sigma_p(\cA)\!\subset\!W^2(\cA)$, $\sigma_{app}(\cA)\!\subset\!\ov{W^2(\cA)}$ and $\sigma(\cA)\!\subset\!\ov{W^2(\cA)}$ if every component of $\C\setminus \ov{W^2(\cA)}$ contains a point of the resolvent set \vspace{-0.5mm}$\rho(\cA)$.

The key advantage of the QNR over the numerical range is that the QNR is, in general, no longer convex; it may consist of at most two components, and even these components need not be convex. Already in \cite{MR1620503}, the non-convexity of the QNR was exploited to show the existence of spectral gaps and spectral-free strips and, in a whole series of subsequent works, it led to novel non-convex spectral enclosures, block diagonalization results and variational principles for eigenvalues in essential spectral gaps, see  \cite{MR2463978}  and the comprehensive biblio\-graphy therein. These results cover unbounded operator matrices with various dominance patterns and applications as diverse as abstract Dirac operators and Ekman boundary layer problems. More recently, the QNR was employed to establish a completely new range of spectral enclosures for damped wave equations via their companion operator matrices in \cite{JTTV}.  
The concept of QNR was also generalized to analytic operator matrix functions $\cL:\cD\to L(\cH_1\oplus\cH_2)$ defined on some domain $\cD\subset \C$, see \cite{zbMATH05795261}, for which the numerical range $W(\cL)\!:=\!\{\la\in\cD: 0\!\in\!W(\cL(\la))\}$ may already fail to be \vspace{-0.5mm}convex.

The non-convexity of the QNR was also used to enhance Krylov type methods to avoid large deviations of consecutive iterates when solving linear systems $\cA x\!=\!b$ for which $0$ lies in the convex hull of the spectrum of $\cA$, see \cite{zbMATH07311970}. Very recently, a new algorithm was developed which makes it possible  to numerically compute QNRs,   especially of large matrices, much more efficiently  than the random vector sampling method used earlier; it relies on maximizing some objective function via steepest ascent methods to obtain points at or near the boundary of the QNR, \vspace{-0.5mm}see \cite{zbMATH07900336}.   

In spite of all this progress, one question on the geometry of the QNR had remained unsolved  for more than 25 years: \emph{Can the QNR have holes?} This question first arose in \cite{MR1826651} in a proof where Jordan curves surrounding the components of the QNR were employed, and it was the motivation for producing the first pictures of QNRs. 
The possible existence of holes is also crucial for the full spectral inclusion $\sigma(\cA)\!\subset\!\ov{W^2(\cA)}$ which requires each component of $\C\!\setminus\! \ov{W^2(\cA)}$ to contain a point of $\rho(\cA)$. The latter is more difficult to check in a hole of the QNR since, there, perturbative Neumann series arguments are \vspace{-0.5mm}prone to~fail.

In this paper we give a positive answer to the above question: \emph{Yes, the QNR can indeed have holes.} Moreover, our examples show that this may occur already  in the matrix case, although the numerous QNR pictures since \cite{MR1826651} had suggested that this phenomenon might occur, if at all, only in infinite dimensions. We emphasize that, even in the matrix case, QNRs cannot be described analytically in general.  To prove that a candidate for a hole visible in a picture is indeed a hole of the corresponding QNR is hence a non-trivial task. For our main example we even succeed in describing the boundary of the hole in the QNR \vspace{-0.5mm}analytically.

 Another question we address is how the number of holes of  the more general block  numerical range $W^n(\cA)$ of an $n\!\times\!n$ operator matrix $\cA$ in $\cH\!=\!\cH_1\oplus \dots \oplus \cH_n$ for $n\!\in\!\N$, $n\!\ge\! 3$,  may grow with the number of blocks and with the dimension of the underlying Hilbert space. The block numerical range (BNR) was first introduced and studied in \cite{MR2003318} for bounded operator matrices and, later, in \cite{MR3795744}, for unbounded diagonally dominant operator matrices.  While $W^3(\cA)$ may have one hole already if $\cA$ is a block-diagonal matrix, none of the pictures produced since \cite{MR2003318} ever showed a cubic numerical range (CNR) with more than one hole. Here we prove that this may indeed occur. More precisely,  for odd $n\!\ge\!3$, the BNR $W^n(\cA)$ may have $\binom {n-1}2$ holes,  even if all components of $\cH$ have dimension $2$. This shows that the number of holes of  $W^n(\cA)$ may grow quadratically in $n$.  For fixed $n$ the number of holes may increase with the dimension of $\cH$, e.g.\  for  $n\!=\!3$, if $\dim\cH\!=\!l\!\ge \!5$, then $W^3(\cA)$ may have $l\!-\!1$ holes and,  if $\dim\cH\!=\!\infty$, it may have infinitely many holes.

The paper is organized as follows. In Section \ref{sec:2} we present a family of $4\!\times\!4$ matrices $\cM_s$, $s\!\in\!(0,1]$, for which we prove that, with respect to the decomposition $\C^4\!=\!\C^2\oplus\C^2$, the quadratic numerical range $W^2(\cM_s)$ has a hole as soon as $s\!>\!0$, and we describe the boundary of this hole for $s\!=\!1$ ana\-lytically.   
We also present  $3\times 3$ matrices $\cA$ and $\cB$ in $\C^3\!=\!\C^2\oplus\C$ for which the QNR is the unit circle or the unit circle with two adjoined segments on~$\I\R$.  Based on these examples, in Section~\ref{sec:3}~we construct $2k\!\times\! 2k$ block matrices  $\wt \cA$ and $\wt \cB$ in $\cH\!=\!(\C^2\oplus\C)^k$ for which  $W^{2k}(\wt\cA)$ has $k$ holes and  $W^{2k}(\wt\cB)$ has $2k\!-\!1$ holes. 
Further, we prove that the number of holes of the BNR of an $n\times n$ block matrix may grow quadratically in $n$, even if we keep the dimension of all components equal to $2$. Finally, for  the case $n\!=\!3$ we show that the number of holes of the CNR may grow with the dimension of $\cH$. We construct  $3\!\times\! 3$ block matrices $\cB_{m}$ in $\C^{m+3}\!=\!\C^2\oplus\C\oplus\C^{m}$ such that  $W^3(\cB_{m})$ has $m\!+\!2$ holes and infinitely many if the third component in $\cH\!=\!\!\C^2\oplus\C\oplus\cH_3$ has infinite~dimension.

\section{Holes in the QNR}
\label{sec:2}

In the following let $\cH$ be a (complex) Hilbert space decomposed as $\cH\!=\!\cH_1\oplus \cH_2$ with (complex) Hilbert spaces $\cH_1$, $\cH_2$. With respect to this decomposition, every bounded linear operator $\cA \!\in\! L(\cH)$ admits an operator matrix \vspace{-1.5mm} representation
\begin{align*}
 \cA=\begin{pmatrix} A & B \\ C & D \end{pmatrix} 
 \in L(\cH_1\oplus\cH_2)
\end{align*}
with bounded linear entries $A\!\in\!L(\cH_1)$, $D\!\in\!L(\cH_2)$, $B\!\in\!L(\cH_2,\cH_1)$ and $C\!\in\!L(\cH_1,\cH_2)$. The quadratic numerical range (QNR) is a generalization of the numerical \vspace{-1mm} range
\begin{align*}
 W(\cA)=\big\{ (\cA x,x): x\in \cH, \|x\|=1 \big\} \subset \C
\end{align*}
of $\cA$ which takes into account the matrix structure of $\cA$ with respect to the decomposition $\cH\!=\!\cH_1\oplus \cH_2$.

\begin{defn}[\cite{MR1620503}]
Define the family of $2\times 2$ matrices
\begin{align*}
 \cA_{f,g}=\begin{pmatrix} (Af,f) & (Bg,f) \\ (Cf,g) & (Dg,g) \end{pmatrix} \in M_2(\C), \quad
 f\in\cH_1, g\in\cH_2,  \|f\|=\|g\|=1.
\end{align*}
Then the \emph{quadratic numerical range} (QNR) of $\cA$ is defined as
\begin{align*}
 W^2(\cA) := \!\!\bigcup_{f\in\cH_1, g\in\cH_2 \atop \|f\|=\|g\|=1} \!\!\sigma_p(\cA_{f,g})
 = \Big\{ \la_\pm \binom fg :  f\in\cH_1, g\in\cH_2, \|f\|=\|g\|=1 \Big\}
\end{align*}
where $\sigma_p(\cA_{f,g})$ denotes the point spectrum of $\cA_{f,g}$ and, for $f\!\in\!\cH_1$, $g\!\in\!\cH_2$,  $\|f\|\!=\!\|g\|\!=\!1$,\begin{align}
\label{eq_QNR_lambda}
    \lambda_\pm\!\begin{pmatrix}f \\ g\end{pmatrix} \!:=\! 
		\frac {(Af,f)\!+\!(Dg,g)}2\!\pm\!\sqrt{ \bigg( \frac{(Af,f)\!-\!(Dg,g)}2 \bigg)^{\!\!2} \!\!+\!(Bg,f)(Cf,g)}.
\end{align}
\end{defn}

\smallskip

The QNR is, in general, no longer convex and may have at most two components; e.g.\ when $B\!=\!0$ or $C\!=\!0$, then clearly $W^2(\cA)\!=\!W(A)\cup W(D)$. However, in general, even if the QNR has two components, they need not be convex. Moreover, the inclusions $W(A)\!\subset\!W^2(\cA)$ and $W(D)\!\subset\!W^2(\cA)$ hold if $\dim\cH_2\!\ge\!2$ and $\dim\cH_1\!\ge\!2$, respectively, see \cite[Thm.\ 1.1.9]{MR2463978}.

The following example of a family of matrices in $\C^4=\C^2\oplus\C^2$, respecting these dimension conditions, finally gives a positive answer to the open problem whether the QNR can have holes.

\begin{thm}
\label{thm:1hole}
With respect to the decomposition $\C^4\!=\!\C^2\oplus\C^2$ the QNRs of the  \vspace{-2mm}matrices 
\begin{equation}
\label{eq_QNR_Ms}
    \cM_s := \left(\begin{array}{cc|cc}
                        	4\iu & 0 & 2s & 0 \\ 
                        	0  & 0 & 0 & 0 \\ \hline
                        	2s  & 0 & 0 & 0 \\
                        	0  & 0 & 0 & 3 \\
    \end{array}\right) \in L(\C^2\oplus\C^2),
		\quad s\in(0,1],
\end{equation}
satisfy
\[
  \big\{ z\!\in\!\C: |z-\iu s^2| = s^2 \big\}  \subset  W^2(\cM_s),  
  \quad 
 \Big(\frac 12 +\iu \Big) s^2\notin W^2(\cM_s);
\]
hence $W^2(\cM_s)$ has a hole.
\end{thm}

\begin{proof}
Let $s\!\in\! (0,1]$ be fixed. To prove the first claim, \vspace{-1mm} we define 
\begin{equation*}
    f_{s,t} := \begin{pmatrix}
        \sqrt{\frac{1+\sin t}{2}}s \\ \sqrt{1-\frac{1+\sin t}{2}s^2}
    \end{pmatrix}, \quad
    g_s := \begin{pmatrix}
        1 \\ 0
    \end{pmatrix}, \quad t\in \Big[-\frac\pi 2,\frac\pi 2\Big].
\end{equation*}
Then,  for $t\!\in\![-\frac\pi 2,\frac\pi 2]$,  we have $\|f_{s,t}\|=\|g_s\|=1$ and, by \eqref{eq_QNR_lambda},
\begin{align*}
    \lambda_\pm\!\binom{f_{s,t}}{g_s} 
		 &= 2\iu \frac{1+\sin t}{2}s^2 \pm \sqrt{\left(2\iu \frac{1+\sin t}{2}s^2\right)^2 + (2s)^2\frac{1+\sin t}{2}s^2}  \\[-1mm]
     &= s^2\left(\iu(1+\sin t) \pm \sqrt{-\big(1+\sin t\big)^2 + 2\big(1+\sin t\big)}\right) 
     \intertext{\pagebreak} \\[-14mm]
     &= s^2\left(\iu(1+\sin t) \pm \sqrt{1-\sin^2 t}\right)  \\
     &= \iu s^2 \pm s^2\mathrm{e}^{\pm \iu t},
\end{align*}
which proves the first claim. To prove the second claim, suppose for a contradiction that $\la_0\!:=\!\big(\frac 12 +\iu \big) s^2\!\in\! W^2(\cM_s)$.
Then there exist normalized $f\!=\!(x_1, x_2)^\top$, $g\!=\!(y_1,y_2)^\top \!\in\! \C^2$ such that $\det \big((\cM_s)_{f,g}-\la_0 \big) \!=\! 0$, i.e.
\begin{align}
\label{eq:qeq}    (12\iu+4s^2)|x_1|^2|y_2|^2 - 4s^2|x_1|^2 -\lambda_0(4\iu |x_1|^2+3|y_2|^2) +  \lambda_0^2=0
\end{align}
where we used $\|g\|\!=\!1$. Taking real and imaginary parts, we conclude~that
\begin{align*}
        4s^2|x_1|^2|y_2|^2 - \frac 32 s^2|y_2|^2 - \frac 34 s^4 &= 0, \\
        12|x_1|^2|y_2|^2 - 2 s^2|x_1|^2 - 3s^2|y_2|^2 + s^4 &= 0.
\end{align*}
Multiplying the first equation by 3 and subtracting $s^2$ times the second equation from it, we arrive at
\begin{align*}
    0 &= - \frac 92 s^2|y_2|^2 - \frac{9}{4}s^4  + 2 s^4|x_1|^2 + 3s^4|y_2|^2 - s^6 \\
      &\le - \frac{9}{4}s^4  + 2 s^4 - s^6 \\
      &= - \frac{1}{4}s^4 - s^6 <0,
\end{align*}
a contradiction; this proves that $\big( \frac 12 + \iu \big) s^2 \notin W^2(\cM_s)$.
\end{proof}

\begin{rem}
A  first version of Theorem \ref{thm:1hole} 
was found by Laurent M\"uller in 2018 during his master's studies at the University of Bern. 
\end{rem}

While, in general, even in the matrix case it is very difficult to determine the QNR analytically, the following theorem provides an analytic description of the hole of $W^2(\cM_s)$. For simplicity, we concentrate on $\cM_1$, i.e.\ the case $s\!=\!1$ in Theorem \ref{thm:1hole}.

\begin{thm}
\label{prop:hole}
The quadratic numerical range $W^2(\cM_1)$ of the \vspace{-1mm} matrix
\begin{equation}\label{eq_QNR_Ms}
    \cM_1 := \left(\begin{array}{cc|cc}
                        	4\iu & 0 & 2 & 0 \\ 
                        	0  & 0 & 0 & 0 \\ \hline
                        	2  & 0 & 0 & 0 \\
                        	0  & 0 & 0 & 3 \\
    \end{array}\right)  \in L(\C^2\oplus\C^2)
  \vspace{-2mm}   
\end{equation}
has a hole $\Omega$ given by
\[
 \Omega \!=\! \Big\{ \!  z\in\C: 0 \!<\! \Im z < 2, \  0\! < \! \Re z\! < h(\Im z)  \Big\}
\]
where the function $h:[0,2]\to[0,1]$ satisfies $h(0)\!=\!h(2)\!=\!0$ and is given by
\[
h (\Im z)\!:= \!\begin{cases}
 \sqrt{1\!-\!(\Im z \!-\! 1)^2}, 
   & \Im z \!\in\! \Big[ 0, \frac{124-8\sqrt{22}}{97}\Big],\!\! \\
  \frac 43 \!-\! \frac 8{3\Im z}\!+\!\Big( \frac 2{\Im z}\!-\!1\Big) 									 \sqrt{\frac{52}9 \!-\! (\Im z \!-\! 2)^2},\!\,\hspace{-2mm}		
   & \Im z \!\in\! \Big[\frac{124-8\sqrt{22}}{97},2\Big].
                \end{cases}		
                \vspace{-2mm}
 \]               													 
\end{thm}

\begin{figure}[ht]
\centering
 \includegraphics[width=.499\linewidth]{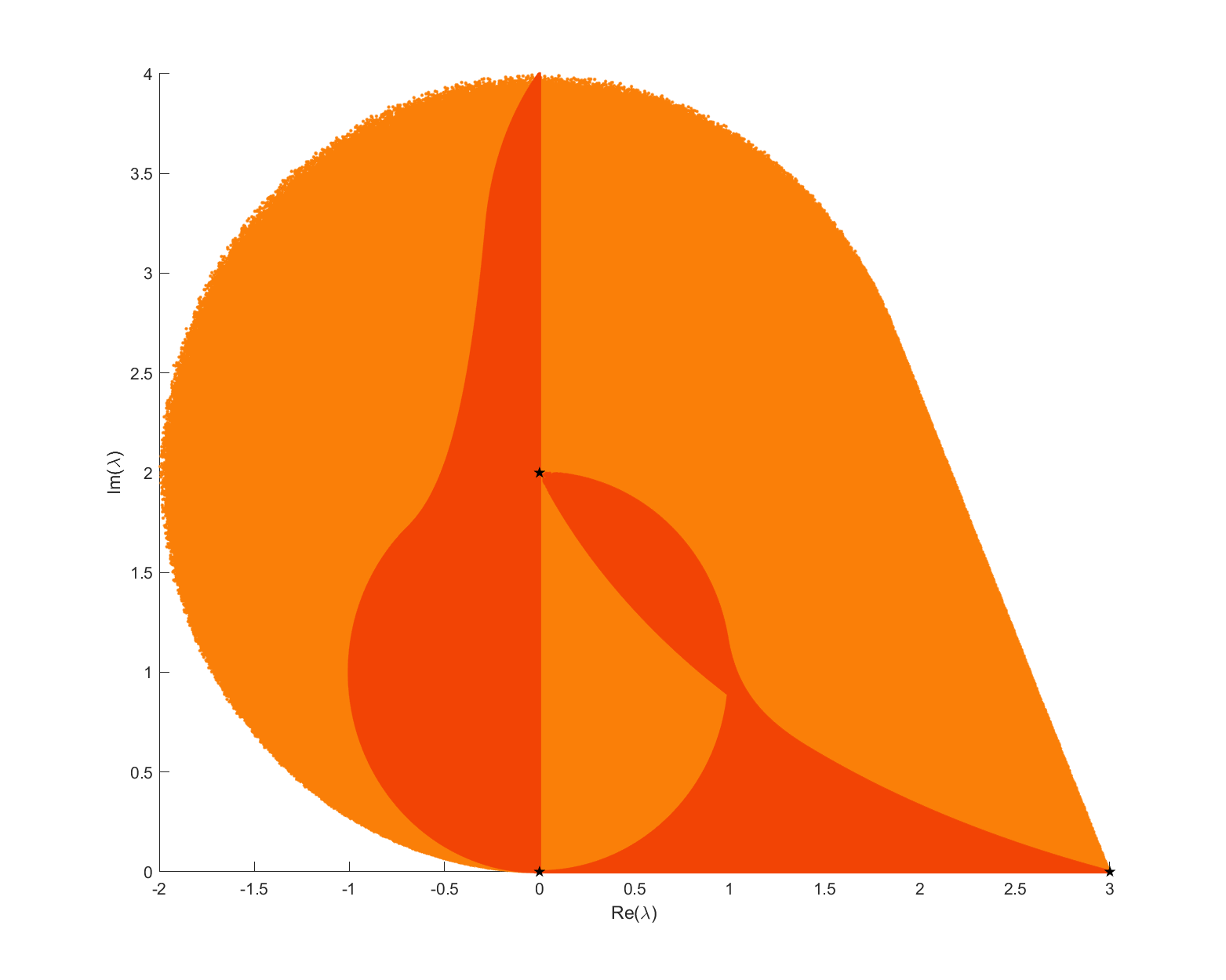}
 \includegraphics[width=.48\linewidth]{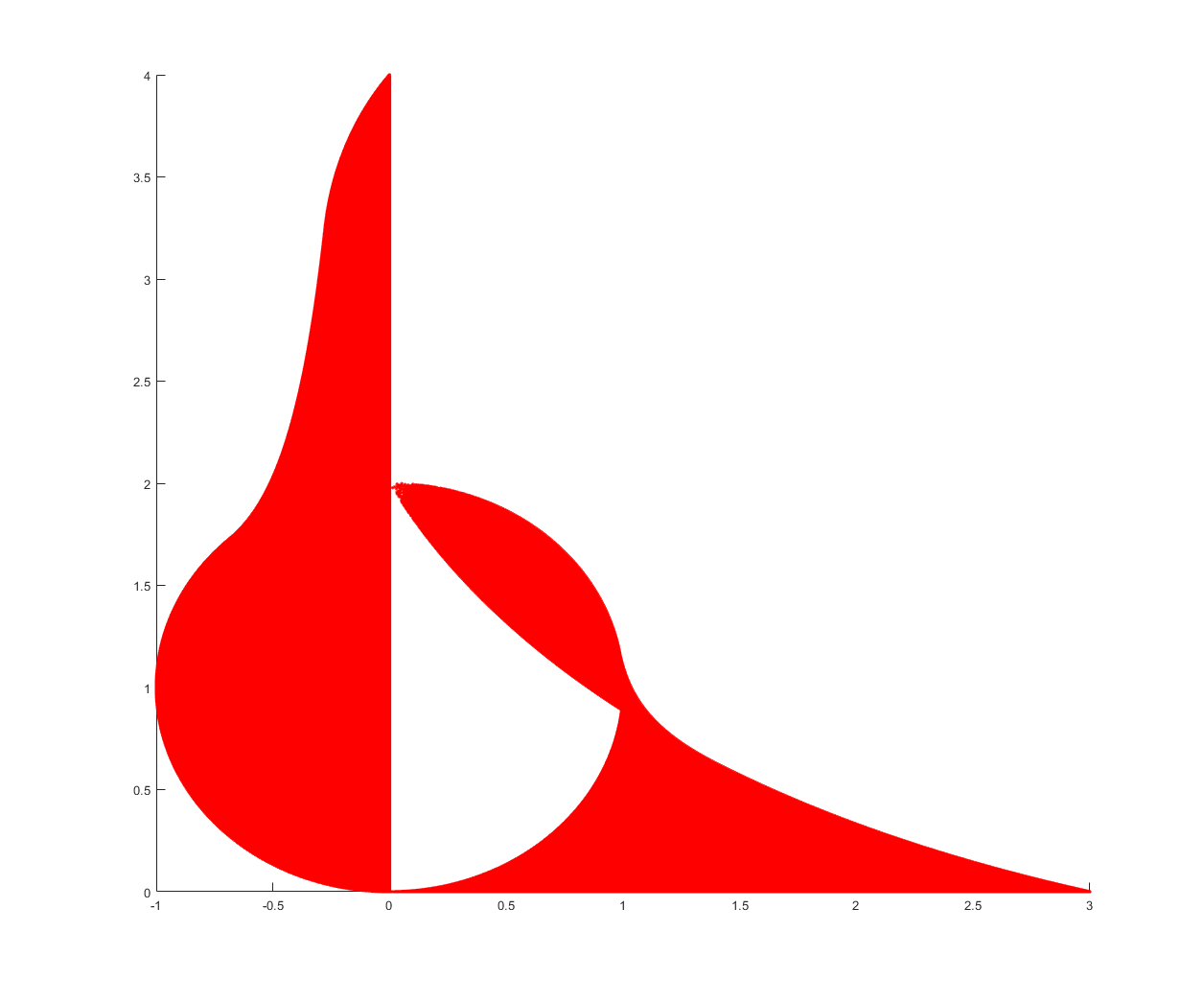}
 \vspace{-2mm}
 \caption{\!Numerical range $W(\cM_1)$ (orange) and quadratic nu\-merical range $W^2(\cM_1)$ (red)  in Theorem \ref{prop:hole}; the stars (left) show the eigenvalues $0$, $3$ and $2\iu$ (double) of~$\cM_1$.\!}
\end{figure}

\begin{proof}
By  \cite[Thm.\ 1.1.9]{MR2463978},  the numerical ranges of the diagonal blocks of $\cM_1$ are contained in $W^2(\cM_1)$, so here $\iu[0,4] \!\subset\! W^2(\cM_1)$ and $[0,3]\!\subset W^2(\cM_1)$. The open bounded set $\Omega$ lies in the open quadrant enclosed by $\iu [0,4]$ and $[0,3]$, 
more precisely, $\Omega\!\subset\!\{z\!\in\!\C: 0 \!<\! \Im z < 2, \,  0\! < \! \Re z\! <\!1\}$.
Hence, to prove $W^2(\cM_1)\cap \Omega\!=\!\emptyset$, it suffices to consider $\la\in W^2(\cM_1)$ with $0 \!<\! \Im \la < 2, \,  0\! < \! \Re \la\! <\!1$.

According to \eqref{eq_QNR_lambda}, we can write   $W^2(\cM_1)\!=\!\Lambda_+\cup \Lambda_-$ \vspace{-1mm} with 
\begin{align*}
\Lambda_\pm:= \Big\{ \lambda_\pm \binom fg : f\!\in\!\cH_1, g\!\in\!\cH_2, \|f\|\!=\!\|g\|\!=\!1\Big\}
=  \Big\{ \mu_\pm \binom xy : x,y\!\in\![0,1]\Big\}
\end{align*}
where $\la_\pm\binom fg$ are the solutions of the quadratic equation $\det ( (\cM_1)_{f,g} \!-\! \la)\!=\!0$, see \eqref{eq:qeq},  for normalized $f\!=\!(x_1, x_2)^\top\!$, $g\!=\!(y_1,y_2)^\top \!\in\! \C^2$ and hence, with $x\!:=\!|x_1|^2$, \vspace{-1mm} $y\!:=\!|y_2|^2\! \in\! [0,1]$, 
\begin{align}
\label{eq_M_EVeq}
 \mu_\pm \binom xy :=
  \frac{3}{2}y + 2\iu x \pm \sqrt{\smash[b]{\!\underbrace{\vphantom{y}\!\!-\!4x^2\!+\!\frac{9}{4}y^2\!-\!4xy\!+\!4x-6 \iu  xy }_{=:d(x,y)}}}.
\\[-1.5mm]
\nonumber
\end{align}
Note that $6xy\!=\!0$ implies $d(x,y)\!\ge\!0$ and, for complex  $\alpha \!+\! \iu \beta \!\in\! \C$ with $\alpha$, $\beta\!\in\!\R$, $\beta\!\ne\!0$ or $\alpha\!\ge\!0$, it is not difficult to see \vspace{-1mm}that
\begin{equation}
\label{eq_M_sqrt}
    \sqrt{\alpha + \iu \beta} =
   \sqrt{\frac{ \sqrt{\alpha^2+\beta^2}+\alpha} {2}}
   + \,{\rm sgn} \,\beta \,\sqrt{\frac{ \sqrt{\alpha^2+\beta^2}-\alpha} {2}}  \, \iu.
 \vspace{-1.5mm}  
\end{equation}
Here $\sqrt{\alpha^2\!+\!\beta^2}\pm\alpha \ge |\alpha|\!-\!|\alpha|\!=\!0$ and, for fixed $\beta$, the function $\alpha \mapsto    \Re \sqrt{\alpha + \iu \beta}$ is monotonically increasing. The latter and the  \vspace{-1mm} inequality
\begin{align}
\nonumber
\alpha \!:=\! \Re d(x,y) & = \Re \bigg( \Big (\frac 32 y \!-\! 2 \iu x \Big)^2 + 4x(1\!-\!y) \bigg)\\[-1mm]
 &=   \Re \bigg( \Big (\frac 32 y\!-\! 2 \iu x \Big)^{\!2}  \bigg) \!+\! 4x(1\!-\!y) 
   \ge  \Re \bigg( \Big (\frac 32 y\!-\! 2 \iu x \Big)^2 \bigg)
\label{eq:last}
\\[-6mm] \nonumber
\end{align}
show \vspace{-2mm} that, for  $d(x,y)=:\alpha+\iu\beta$,
\begin{equation}
\label{eq:verylast}
\Re \sqrt{d(x,y)} = \Re \sqrt{\alpha+\iu \beta} \ge \Re \sqrt{ \Big (\frac 32 y\!-\! 2 \iu x \Big)^2} = \frac 32 y
\end{equation}
because the principal square root satisfies $\Re \sqrt{z^2}= \Re z$ if $\Re z \ge 0$. 
Since  $\beta\!=\!-6xy\!\le\!0$,  the inequalities \eqref{eq:verylast} and 
$\Re   \sqrt{\alpha + \iu \beta}\!\ge\! 0$, together with \eqref{eq_M_EVeq} and \eqref{eq_M_sqrt}, yield  \vspace{-1mm} that
\[
   \Re \mu_-\binom xy  \leq \frac 32 y \!-\! \Re \sqrt{ d(x,y)} 
      \le 0, \quad
      \Re \mu_+\binom xy \geq \frac 32 y \ge 0;
\vspace{-1mm}      
\]    
hence we only need to consider $\la_+\binom fg \!=\! \mu_+\binom xy \!\in\! \Lambda_+$.
Moreover, by \vspace{-1mm}  \eqref{eq_M_EVeq},~\eqref{eq_M_sqrt},  
\begin{equation}
\label{Immu+}
    \Im \mu_+ \binom xy \!=\! 2x  - \sqrt{
     \frac{\sqrt{  \alpha^2\! +\! (6xy)^2 } \!-\! \alpha}2  }  \le 2x \le 2.
\end{equation}
On the other hand, $\la =\mu_+\binom xy \!\in\! W^2(\cM_1)$, see
\eqref{eq:qeq} for $s\!=\!1$, also satisfies
\begin{equation*}
    (12\iu +4)xy-4x-(4\iu x+3y)\lambda + \lambda^2 = 0.
\end{equation*}
Taking  real and imaginary parts, we find  that
\begin{align}
\label{eq_M_re}
    4xy - 4x + 4\Im\!\lambda \,x - 3\Re\!\lambda \,y + (\Re \lambda)^2 - (\Im \lambda)^2 &=0,\\
\label{eq_M_im}    
    12xy - 4\Re\! \lambda\, x - 3\Im\! \lambda \,y + 2\Re \lambda \Im \lambda&=0.
\end{align}
If $ \Im \lambda\!=\!4x \in [0,4]$, then \eqref{eq_M_im} shows that $\Re \la \!=\! 0$ or $\Im \lambda\!=\!0$. Then, by \eqref{eq_M_re}, the former yields that $\Im \lambda\!=\!0$ or $y\!=\!1$, while the latter yields that $\Re\la\!=\!0$ or $\Re\lambda= 3y$; note that all these cases  correspond to $\la \!\in\!\iu [0,4] \cup [0,3] \subset W^2(\cM_1)$, see above, but $\la\!\notin\!\Omega$.

If $ \Im \la \!\neq\! 4x$, we can solve \eqref{eq_M_im} for $y$ and conclude that
\begin{equation}
\label{eq:y}
    y = \frac{4x-2\Im \lambda}{12x-3\Im \lambda}\Re \lambda = \frac{2(2x-\Im\lambda)}{3(4x-\Im \lambda)} \Re\lambda.
\end{equation}
This and the condition $y\!\in\![0,1]$ restrict $x\!\in\![0,1]$ to the smaller interval $x\!\in\![\Im\lambda/2,1]$, see \eqref{Immu+}.  Plugging \eqref{eq:y} into \eqref{eq_M_re} and eliminating the de\-nominators, we find a quadratic equation $F(a,b,x)=0$ in both $a:=\Re \lambda\!>\!0$ and $x\!\in\![\Im\lambda/2,1]$, with $b:=\Im\lambda\!\in\!(0,2)$ as a parameter where 
\begin{align}
\label{eq:Fpolx}
F(a,b,x)
:=&
16(a\!+\!3b\!-\!3)x^2
\!+\!b(12\!-\!8a\!-\!24b)x
\!+\!3b(a^2\!+\!b^2)
\\
\label{eq:Fpola}
=&
3ba^2
\!+\!
(16x^2\!-\!8bx)a
\!+\!
48bx^2\!-\!48x^2\!+\!12bx\!-\!24b^2x\!+\!3b^3 .
\end{align}
If we fix $b$, we can solve $F(a,b,x)=0$ for $a$ and obtain a function $a(x)$ depending on $x\!\in\![b/2,1]$  and solving the implicit equation $F(a(x),b,x)=0$, 
which is \vspace{-1mm}given~by
\begin{align}
\label{eq_M_Real}
\hspace{-5mm}   
a(x) \!=\! \frac{4x}{3}\!-\!\frac{8x^2}{3b} \!+\! \frac 1{3b} \sqrt{-9b^4\!+\!72b^3x\!-\!4b^2x(32x\!+\!9)\!-\!16b x^2(4x\!-\!9)\!+\!64x^4}.
\\[-7mm] \nonumber
\end{align}%
By Vieta's formula and \eqref{eq:Fpola}, the product of the zeros of the quadratic polynomial $F(\cdot,b,x)$ equals $F(0,b,x)/(3b)$. At the boundary points $x= b/2$ and $x=1$, we have
\[
 F(0,b,b/2)=3b^2(b-2)<0, \quad F(0,b,1)=3(b-2)^2(b-4)<0,
\]
and the quadratic polynomial $F(0,b,\cdot)$ is convex if $b\!\in\!(1,2)$ and concave if $b\!\in\!(0,1]$. Therefore $F(0,b,x)\!<\!0$ for $x\!\in\![b/2,1]$ if $b\!\in\!(1,2)$. If $b\!\in\!(0,1]$, then $\partial_xF(0,b,b/2)\!=\!12b(2b-3)\!<\!0$ so that $F(0,b,\cdot)$ is decreasing on $[b/2,1]$. Hence $F(0,b,x)\!<\!0$ for $x\!\in\![b/2,1]$ also follows if $b\!\in\!(0,1]$. Altogether, for $b\!\in\!(0,2)$ and $x\!\in\![b/2,1]$, $F(\cdot,b,x)$ has two real zeros of opposite sign, the radicand in \eqref{eq_M_Real} is positive and $a(x)$ is the positive zero. 
Conversely, since
\begin{align*}
F(3,b,x)
&\!=\! 3b\big(16x^2\!-\!(4\!+\!8b)x\!+\!9\!+\!b^2\big)
\!=\! 3b\left(16\left(x\!-\!\frac{1\!+\!2b}{8}\right)^2  \!+\!\frac{35}{4}\!-\!b\right)\!>\!0
\end{align*}
and $F(0,b,x)\!<\!0$, the unique positive zero $a(x)$ of $F(\cdot,b,x)$ satisfies the strict inequalities $0\!<\!a(x)\!<\!3$. Hence, by \vspace{-1mm}  \eqref{eq:y},
\[
0\leq y=\frac{2(2x-b)}{3(4x-b)}a(x) \leq\frac{a(x)}{3}<1,
\]
so that $a(x)\!+\!\I b \!\in\! W^2(M_1)$ for every
$x\in[b/2,1]$.
Altogether, this proves that the range of $a(x)\!=\!(\Re\lambda)(x)$, $x\!\in\![b/2,1]\!=\![\Im\lambda/2,1]$, is the horizontal cross-section of $W^2(\cM_1)$ at $b\!=\!\Im\lambda$ in the right upper quadrant.

Since $a$ is continuous on $[b/2,1]$, its range is an interval the end-points of which are either the values of $a$ at the boundary points $x\!=\!b/2$ and $x\!=\!1$ or the values of $a$ at a critical point. It is not difficult to see that
\begin{align}
a(b/2) & = \sqrt{1- (b-1)^2}=: h_1(b), \\[-1mm]
a(1) & = \frac43-\frac8{3b} + \left(\frac2b-1\right) \sqrt{\frac{52}{9}-(b-2)^2}=: h_2(b),
\\[-6mm] \nonumber
\end{align} 
where $h_2$ can be extended continuously to $0$ by $3$, 
and  \vspace{-0.5mm} hence
\begin{equation}
\label{eq:Fh1h2}
  F(h_1(b),b,b/2)=0, \quad F(h_2(b),b,1)=0.
\vspace{-0.5mm}  
\end{equation}
Note that in $(0,2)$ the curves $h_1$, $h_2:[0,2]\!\to\![0,\infty)$ intersect at $b_0\!:=\!\frac{124-8\sqrt{22}}{97}$ and  the function $h:[0,2]\!\to\![0,1]$ in Theorem \ref{prop:hole} satisfies $h\!=\!\min\{h_1,h_2\}$.

To determine the critical points of $a$ in $(b/2,1)$, we implicitly differentiate $F(a(x),b,x)\!=\!0$ to obtain $F_a(a(x),b,x) a'(x) \!+\! F_x(a(x),b,x) \!=\! 0$ so~that
\begin{align}
\label{eq:aprime}
\hspace{-2.5mm}
a'(x)\!=\!0 \implies F_x(a(x),b,x) \!=\! 32(a(x)\!+\!3b\!-\!3)x \!+\! 4b(3\!-\!2a(x)\!-\!6b) \!=\! 0.
\hspace{-1.5mm}
\end{align}
If $a(x)\!+\!3b\!-\!3=0$, we obtain a contradiction in the last identity. So we can solve \eqref{eq:aprime} for $x$ and insert this into \eqref{eq:Fpolx} to eliminate $x$ therein. From this we conclude that, if $x$ is a critical point of $a$, then the value $a(x)$  satisfies
\[
P(a(x),b)
:=
12a(x)^3+4(8b-9)a(x)^2-12b(b-1)a(x)-9b
=0.
\]
In the sequel we show that, for $b\!\in\!(0,2)$,  the cubic polynomial $P(\cdot,b)$ has precisely one positive real root $a_0$ satisfying $a_0\!\ge\!\min\{ h_1(b),h_2(b)\} \!=\! h(b)$. If $b\!\in\![1,2)$, then the sign pattern $+, \mathrm{sgn}(8b-9), -, -$ (the third coefficient vanishes for $b=1$) of the coefficients of $P(\cdot,b)$ exhibits one sign change; hence, by Descartes' rule, $P(\cdot,b)$ has precisely one positive real root. If $b\!\in\!(0,1)$, then 
\[
 P_a(a,b)\!=\!36 a^2\!+\!8(8b\!-\!9)a\!+\!12b(1\!-\!b)
 \vspace{-1mm} 
\] 
and $P_a(\cdot,b)$ has two real zeros since its discriminant  
$64(91b^2-171b+81)=$ $64\left(91(b\!-\!\frac{171}{182})^2\!+\!\frac{243}{364}\right)\!>\!0$. 
These zeros $a_\pm(b)$ of $P_a(\cdot, b)$ are given \vspace{-0.5mm}by
\[
 a_\pm(b):= \frac 19 \Big( -8b+9 \pm \sqrt{91b^2-171b+81} \Big).
\] 
By Vieta's formulas, $a_-(b)a_+(b)\!=\!b(1-b)/3>0$, so both zeros have the same sign and,  since $a_-(b)\!+\!a_+(b)\!=\!2(9\!-\!8b)/9\!>\!0$, this sign is positive. Hence $0\!<\!a_-(b)\!<\!a_+(b)$. Further, $a_-(b)$ is a local maximum of $P(\cdot,b)$, while $a_+(b)$ is a local minimum of  $P(\cdot,b)$. Thus, if we show that $P(a_-(b),b)\!<\!0$, then also $P(a_+(b),b)\!<\!0$ and it follows that $P(\cdot,b)$ has precisely one positive~root also if $b\!\in\!(0,1)$. 
%

To show $P(a_-(b),b)\!<\!0$, we use polynomial division of $P(\cdot,b)$ by $P_a(\cdot,b)$ to see that
\[
P(a,b)
\!=\!
\left(\frac a3\!+\!\frac{8b\!-\!9}{27}\right)P_a(a,b)
\!-\frac1{27}
\Bigl(
8a(91b^2\!-\!171b+81)
+b(-96b^2\!+\!204b\!+\!135)
\Bigr).
\]
Since $P_a(a_-(b),b)=0$, this implies
\begin{align}
\label{eq:Pa-b}
\hspace{-3mm} 
 P(a_-(b),b) \! &= \!-\frac1{27}
\bigl(
8a_-(b)(\underbrace{91b^2\!-\!171b+81}_{=:p(b)})
+b(\underbrace{-96b^2\!+\!204b\!+\!135}_{=:q(b)})
\bigr).
\\[-7mm] \nonumber
\end{align}
It is elementary to check that the quadratic polynomials $p$ and $q$ satisfy $p\!>\!0$ for all $b\!\in\!\R$ since
$p(b)= 91(b\!-\!\frac{171}{182})^2\!+\!\frac{243}{364}\!>\!0$, see above, 
 and $q(b)\!>\!0$ if $0\!\le\! b\!\le\! 2$ since $q(0)\!=\!135\!>\!0$, $q(2)\!=\!159\!>\!0$, and 
$q$ is concave. Hence $ P(a_-(b),b)\!<\!0$ by \eqref{eq:Pa-b}.

Now it remains to be shown that the only positive zero $a_0$ of $P(\cdot,b)$ sa\-tisfies $a_0 \!\ge\! h(b)$. Since $P(0,b)\!=\!-9b\!<\!0$, this follows if we prove $P(h(b),b)\!\le\!0$ or, \vspace{-0.5mm} equivalently,
\begin{alignat}{2}
\label{eq:Ph1h2}
 P(h_1(b),b)\!\le\!0 \  \ \mbox{ if }  \ b\!\in\!\big( 0, b_0\big], 
\quad 
 P(h_2(b),b)\!\le\!0 \  \ \mbox{ if }  \ b\!\in\!\big[b_0,2\big),
 \\[-6.5mm] \nonumber
\end{alignat}
with $b_0\!:= \!(124\!-\!8\sqrt{22})/97$.  It is easy to see that, since $h_1(b)=\sqrt{b(2-b)}$, 
\begin{equation}
\label{eq:PbB}
P(h_1(b),b)\!=\!
-b\,Q(b), \quad 
Q(b)
\!:=\!
\underbrace{32b^2\!-\!100b\!+\!81}_{=:r(b)}
\!+\!
(24b\!-\!36)\sqrt{b(2\!-\!b)}.
\vspace{-2mm}
\end{equation}
Since  $r$ has its minimum at $b\!=\!25/16$, $r(25/16)\!=\!23/8>0$ and $r$ is convex, we have $r\!>\!0$ for $b\!\in\!\R$.  Further, $b_0\!<\!1$ implies that $36-24b>0$ for $b\!\in\!(0,b_0)$ and hence
\[
Q(b)\!=\!0 \implies (32b^2\!-\!100b\!+\!81)^2\!=\!(36\!-\!24b)^2b(2\!-\!b).
\]
The difference of the left and right side above turns out to be a perfect square and hence
\begin{align*}
Q(b)\!=\!0 & \implies (32b^2\!-\!100b\!+\!81)^2\!-\!(36\!-\!24b)^2b(2\!-\!b)\!=\! (40b^2\!-\!116b\!+\!81)^2\!=\!0 \\[-1.5mm]
& \implies b_\pm = \frac 1{20} \Big( 29\pm \sqrt{31} \Big).
\end{align*}
Estimating $\sqrt{31}\!<\!6$, $\sqrt{22}\!>\!4$, we find that the smaller root $b_-$ of $Q$ satisfies
\[
 b_- > \frac 1{20} \big( 29-6\big)  = \frac{23}{20} > 1 > \frac{92}{97} =  \frac 1{97} \big( 124 -8 \cdot 4 \big) > b_0.
\]
Together with $Q(0)\!=\!81\!>\!0$ and the continuity of $Q$, this implies that $Q(b)\!>\!0$ for $b\!\in\![0,b_0]$ and hence, by \eqref{eq:PbB},  that $P(h_1(b),b)\!<\!0$ for $b\!\in\!(0,b_0]$, which proves the first claim in \eqref{eq:Ph1h2}.

To prove the second claim in \eqref{eq:Ph1h2}, we note that, by \eqref{eq:Fh1h2}, $x\!=\!1$~is a real zero of the quadratic polynomial $F(h_2(b),b,\cdot)$. Thus, both zeros must be real and hence the discriminant (with respect to $x$) is non-negative, i.e.\
\[
  0 \le {\rm disc}_x F(h_2(b),b,\cdot) = -16bP(h_2(b),b),
\]
which implies that $P(h_2(b),b)\!\le\! 0$ for $b\!\in\![b_0,2)$, as required.

Altogether, $h(b)=\min\{h_1(b),h_2(b)\}$ is the left endpoint
of the horizontal cross-section of $W^2(M_1)$ in the right
upper quadrant for $b\in(0,2)$. Since also
$\I[0,2]\subset W^2(M_1)$, we have
$\partial\Omega\subset W^2(M_1)$ and
$\Omega\cap W^2(M_1)=\emptyset$.
Hence $\Omega$ is a bounded connected component of
$\C\setminus W^2(M_1)$.
\end{proof}

There are even  examples of $3\times 3$ matrices for which the QNR has the very simple form of a circle.  To achieve this, one of the components has to be one-dimensional since only then   the (in general  non-convex) QNR need not contain the (convex) numerical ranges of the diagonal elements.

\begin{prop}
\label{prop_M_nestedBNR}
\!With respect to the decomposition $\C^3\!=\!\C^2\!\oplus\C$,  the QNRs of the  matrices
\begin{equation}\label{eq_M_BO}
  \cA:=\left(\begin{array}{c c | c}
                        	3\iu & 0 & 2 \\ 
                        	0  & -\iu & 0 \\
                        	\hline 
                        	2  & 0 & -\iu \\
    \end{array}\right), \quad
 \mathcal{B} := \left(\begin{array}{c c | c}
                        	5\iu & 0    & \frac{3}{2} \\ 
                        	0   & -4\iu & 0\\
                        	\hline 
                        	\frac{3}{2} & 0 & -\frac{\iu}{4}
    \end{array}\right)\in L\left(\C^2\oplus\C\right)   
\end{equation}
are the unit circle and the unit circle plus two segments on the imaginary axis, more precisely,
\begin{itemize}
\item[{\rm i)}]  $ W^2(\cA) = S_1(0) := \big\{ z\in\C:|z| = 1\big\}$,
\item[{\rm ii)}]  $ W^2(\cB) =  S_1(0) \cup 
\iu\Big[\!-\!4,\!-\dfrac 14 \Big] \cup \iu \Big[\dfrac 18 \big(19\!-\!3\sqrt{33}\big),   \dfrac 18 \big(19\!+\!3\sqrt{33}\big)\Big] $.
\end{itemize}
\end{prop}

\begin{proof}
i) For $\la\!\in\!W^2(\cA)$ there exist $f\!=\!(f_1,f_2)^\top\!\!\in\!\C^2$, $g\!\in\!\C$, $|f_1|^2\!+\!|f_2|^2\!=\!1$, $|g|\!=\!1$, with $\det(\cA_{f,g}-\la)=0$ where
\[
  \cA_{f,g} =
  \begin{pmatrix} 
  3\iu |f_1|^2 \!-\! \iu|f_2|^2 & 2g\ov{f_1} \\ 2 f_1 \ov{g} & -\iu |g|^2
  \end{pmatrix}  =
  \begin{pmatrix} 
  4\iu |f_1|^2 \!-\! \iu & 2g\ov{f_1} \\ 2 f_1 \ov{g} & -\iu
  \end{pmatrix}.
\]
Since $|f_1|^2\!+\!|f_2|^2\!=\!1$, we can parametrize $|f_1|\!=\!\sin t$, $|f_2|\!=\!\cos t$ with~ $t\!\in\![0,\frac \pi 2]$ and obtain,  \vspace{-1mm} by \eqref{eq_QNR_lambda}, 
\begin{align*}
  \la_\pm \binom fg 
  &\!=\!  \iu (2|f_1|^2\!-\!1) \!\pm\! \sqrt{ -( 2 |f_1|^2 \!-\!1)^2 +1 } \\[-2mm]
  &\!=\!  \iu(2\sin^2 t \!-\!1 )\!\pm\! \sqrt{-(2\sin^2 t\!-\!1)^2\!+\!1} \\
  &\!=\!   -\iu \cos (2t) \!\pm\! \sqrt{ 1 \!-\!  \cos^2(2t)} =
              \pm\! \sin(2t)  -\iu \cos (2t) \ \!=\! -\iu \e^{\pm 2\iu t}.
\end{align*}
Therefore
\begin{align*}
  W^2(\cA)\!&=\!\Big\{ \la_\pm \binom fg\!:\! f\!\in\!\C^2\!,g\!\in\!\C, \| f \|^2\!\!=\!|g|\!=\!1 \Big\}
  \!=\! \Big\{ \!\!-\!\iu \e^{\pm 2\iu t}\!:\! t\!\in\!\!\Big[0,\frac \pi 2\Big]\Big\} \!=\!S_1(0). 
\end{align*}
ii) For $\la\!\in\!W^2(\cB)$ there exist $f\!=\!(f_1,f_2)^\top\!\!\in\!\C^2$, $g\!\in\!\C$, $|f_1|^2\!+\!|f_2|^2\!=\!1$, $|g|\!=\!1$, with $\det(\cB_{f,g}-\la)=0$ where
\[
  \cB_{f,g} =
  \begin{pmatrix} 
  5\iu |f_1|^2 \!-\! 4 \iu|f_2|^2 & \frac 32 g\ov{f_1} \\ \frac 3 2 f_1 \ov{g} & - \frac 14 \iu |g|^2
  \end{pmatrix}  =
  \begin{pmatrix} 
  9\iu |f_1|^2 \!-\! 4\iu & \frac 32 g\ov{f_1} \\ \frac 32 f_1 \ov{g} & - \frac 14 \iu
  \end{pmatrix}.
\vspace{-1mm}  
\]
Hence 
\begin{align*}
  \la_\pm \binom fg 
  &\!=\! \frac 12  \Big(9 |f_1|^2\!-\!\frac{17}4 \Big) \iu \!\pm\! \sqrt{ - \Big( \frac 12 \Big( 9 |f_1|^2 \!-\!\frac {17}4\Big)\Big)^2\!\!+\!1 }=: \iu s(x)\! \pm \!\sqrt{1\!-\!s(x)^2}
 \end{align*} 
 with $x=|f_1|^2 \in [0,1]$. In contrast to the previous case, it may now happen that the term under the square root becomes negative, more  \vspace{-1mm} precisely,
 \[
  1-s(x)^2<0 \iff |s(x)|>1 \iff x \!\in\! \Big[ 0, \frac 14 \Big) \vee x\!\in\! \Big( \frac{25}{36},1 \Big];
 \]
in this case $\la_\pm \binom fg \!=\! \iu (s(x)\!\pm\! \sqrt{s(x)^2\!-\!1})$  is purely imaginary and  $s([0,\frac 14))\!=\![-\frac{17}8,-1)$, $s((\frac{25}{36},1] )\!=\!(1,\frac{19}8]$.
 The function $t_\pm(u)\!:=\!u\!\pm\! \sqrt{u^2\!-\!1}$ has the property that $t_+$ is monotonically decreasing for $u\!\le\!-1$ and monotonically increasing for $u\!>\!1$, while it is the other way round for $t_-$. It follows  \vspace{-0.5mm}that
 \begin{align*}
  &\Big\{ \la_+  \binom fg \!:\! f\!\in\!\C^2\!, g\!\in\!\C, \|f\|^2\!=\!|g|^2\!=\!1\Big\} \cap \iu \R
   \!=\! \iu \Big[\!\!-\!\!1,-\frac 14 \Big]\! \cup \iu  \Big[ 1, \frac 18 (19\!+\!3\sqrt{33} )\Big], \\
   &\Big\{ \la_-  \binom fg \!:\! f\!\in\!\C^2\!, g\!\in\!\C, \|f\|^2\!=\!|g|^2\!=\!1\Big\} \cap \iu \R \!=\! 
  \iu  [-4,-1] \cup \iu\Big[\frac 18(19\!-\!3\sqrt{33}),1 \Big].  
  \end{align*}
Further, $s([\frac 14,\frac{25}{36}]) \!=\![-1,1]$, so we can  parametrize $s(x)\!=\!\sin t$ with~ $t\!\in\![-\frac \pi 2,\frac \pi 2]$ and obtain, analogously to the case of $\cA$ above, that $S_1(0) \!\subset\! W^2(\cB)$. 
\end{proof}

\section{Block numerical range}
\label{sec:3}

In the previous section we showed that the quadratic numerical range can have one hole.
Since the QNR is the special case $n=2$ of the more general block numerical range for $n\times n$ operator matrices  in $\cH\!=\!\cH_1\oplus \cdots \oplus \cH_n$ first introduced in  \cite{MR2003318}, a natural question to ask is how the maximal number of holes depends on the number $n$ of components of  $\cH$ and on the total dimension of $\cH$.

Suppose that  $n\in \N$, $\cH_1$, $\dots$, $\cH_n$ are (complex) Hilbert spaces and
$\cH\!=\!\cH_1\oplus \cdots \oplus \cH_n$. With respect to this decomposition, every  operator $\cA \in L(\cH)$ has 
an $n\times n$  operator \vspace{-1mm} matrix representation \index{block operator matrix representation}\index{block operator matrix}
\begin{equation}
\label{eq:block} 
  \cA = \big( A_{ij} \big)_{i,j=1}^n = \begin{pmatrix} A_{11} & \!\!\dots\!\! & A_{1n} \\ \vdots & & \cdots \\ A_{n1} & \!\!\dots\!\! &  A_{nn}   \end{pmatrix}
  \in L(\cH_1\oplus \cdots \oplus \cH_n)
\vspace{-1mm}
\end{equation}
with entries $A_{ij} \in L(\cH_j,\cH_i)$, $i,j=1,\dots,n$. 

\begin{defn}[\cite{MR2003318}]
Let $n\!\in\!\N$. For $x\!=\!(x_i)_{i=1}^n \!\in\! \cH$, $x_i \!\in\! \cH_i$, $\|x_i\|\!=\!1$, we define the $n\times n$ \vspace{-1.5mm} matrices  
\begin{equation}
  \cA_x \! :=\! \big( (A_{ij}x_j,x_i ) \big)_{i,j=1}^n \!=\! 
  \begin{pmatrix} (A_{11}x_1,x_1) & \!\!\!\dots\!\!\! & (A_{1n}x_n,x_1) \\ \vdots & & \vdots \\
(A_{n1}x_1,x_n)& \!\!\!\dots\!\!\! & (A_{nn}x_n,x_n) \end{pmatrix} \!\in\! M_n(\C).
\vspace{-0.5mm}
\end{equation}
Then the \vspace{-0.5mm} \emph{block numerical range} (BNR)  of $\cA$ is defined as
\begin{equation}
\label{bnrdef}
   W^n(\cA) := \bigcup_{x_i \in \cH_i \atop \|x_i\| = 1} \sigma_{\rm p}(\cA_x).
\vspace{-1mm}
\end{equation}
\end{defn}

The block numerical range $W^n(\cA)$ of order $n$ generalizes both the numerical range ($n\!=\!1$) and the quadratic numerical range ($n\!=\!2$)  and it shares the spectral inclusion property with both,  i.e.\ $\sigma_p(\cA) \!\subset\! W^n(\cA)$ and   $\sigma(\cA) \!\subset\! \overline{W^n(\cA)}$, see  \cite[Thm.\ 1.11.6]{MR2463978}. 
Further,  $W^n(\cA)$ may~have at most $n$ components which need not be convex
and, upon refinement of the decomposition $\cH\!=\!\cH_1\oplus \cdots \oplus \cH_k \oplus \cdots \oplus \cH_n\!=\!\cH_1\oplus \cdots \oplus \cH_k^1 \oplus \cH_k^2 \oplus \cdots \oplus \cH_n$, \linebreak the corresponding BNRs satisfy $W^{n+1}(\cA)\!\subset\! W^n(\cA)$, see~ \cite[Thm.\ 1.11.13]{MR2463978}.

Our first proposition shows that the number of holes of a 
block numerical range of order~$n$ may grow linearly in $n$.


\begin{prop}
\label{prop_HO_nestedCircles}
Let $\cA$, $\cB \in L(\C^2\oplus\C)$ be  as in \eqref{eq_M_BO}, $k\!\in\!\N$, and define  the $2k \times 2k$ block \vspace{-1mm} matrices
\begin{equation}
    \widetilde \cA
     \!:=\! \begin{pmatrix} \cA\!\!&\!\! \!&\!\!\!&\!\!\\\!\!&\!\!\frac{1}{2} \cA\!\!&\!\!\!&\! \\\!\!&\!\!\!&\! \ddots\!\!&\!\!\\\!\!&\!\!\!&\!\!\!&\!\! \frac{1}{k}\cA \end{pmatrix},
\quad     
\widetilde \cB
     \!:=\! \begin{pmatrix} \cB\!\!&\!\!\!&\!\!\!&\!\!\\\!\!&\!\!\frac{1}{2} \cB\!\!&\!\!\!&\! \\\!\!&\!\!\!&\! \ddots\!\!&\!\!\\\!\!&\!\!\!&\!\!\!&\!\! \frac{1}{k} \cB \end{pmatrix}\in L \big((\C^2\oplus \C)^k\big).
\end{equation}
Then, with respect to the decomposition $\C^{3k}=(\C^2\oplus\C)^k$, 
the block numerical ranges $W^{2k}(\widetilde\cA)$, $W^{2k}(\widetilde\cB)$ are given \vspace{-2mm} by
\begin{align*}
    W^{2k}(\widetilde\cA) &= \hspace{3.5mm} \bigcup_{\ell=1}^k S_\frac{1}{\ell}(0), \\[-1.5mm]
    W^{2k}(\widetilde \cB) & = \bigg( \bigcup_{\ell=1}^k S_\frac{1}{\ell}(0)
    \bigg) \cup \iu\Big[\!-\!4,\!-\dfrac 1{4k} \Big] \cup \iu \Big[\dfrac 1{8k} \big(19\!-\!3\sqrt{33}\big),   \dfrac 18 \big(19\!+\!3\sqrt{33}\big)\Big];
\end{align*} 
hence  $W^{2k}(\widetilde\cA)$ has $k$ holes and $W^{2k}(\widetilde\cB)$ has $2k\!-\!1$ holes.
\end{prop}


\vspace{-5mm}

\begin{figure}[ht]
\centering
 \includegraphics[width=.42\linewidth]{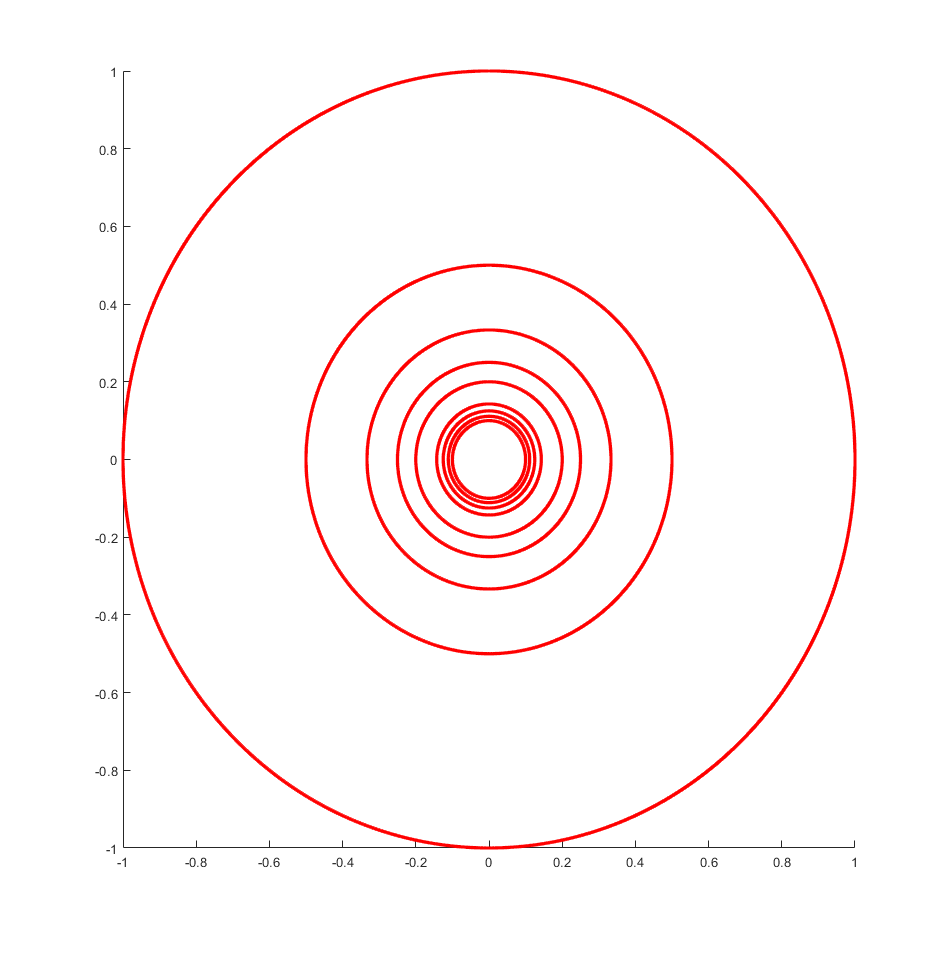}
\hspace{-3mm}
\includegraphics[width=.42\linewidth]{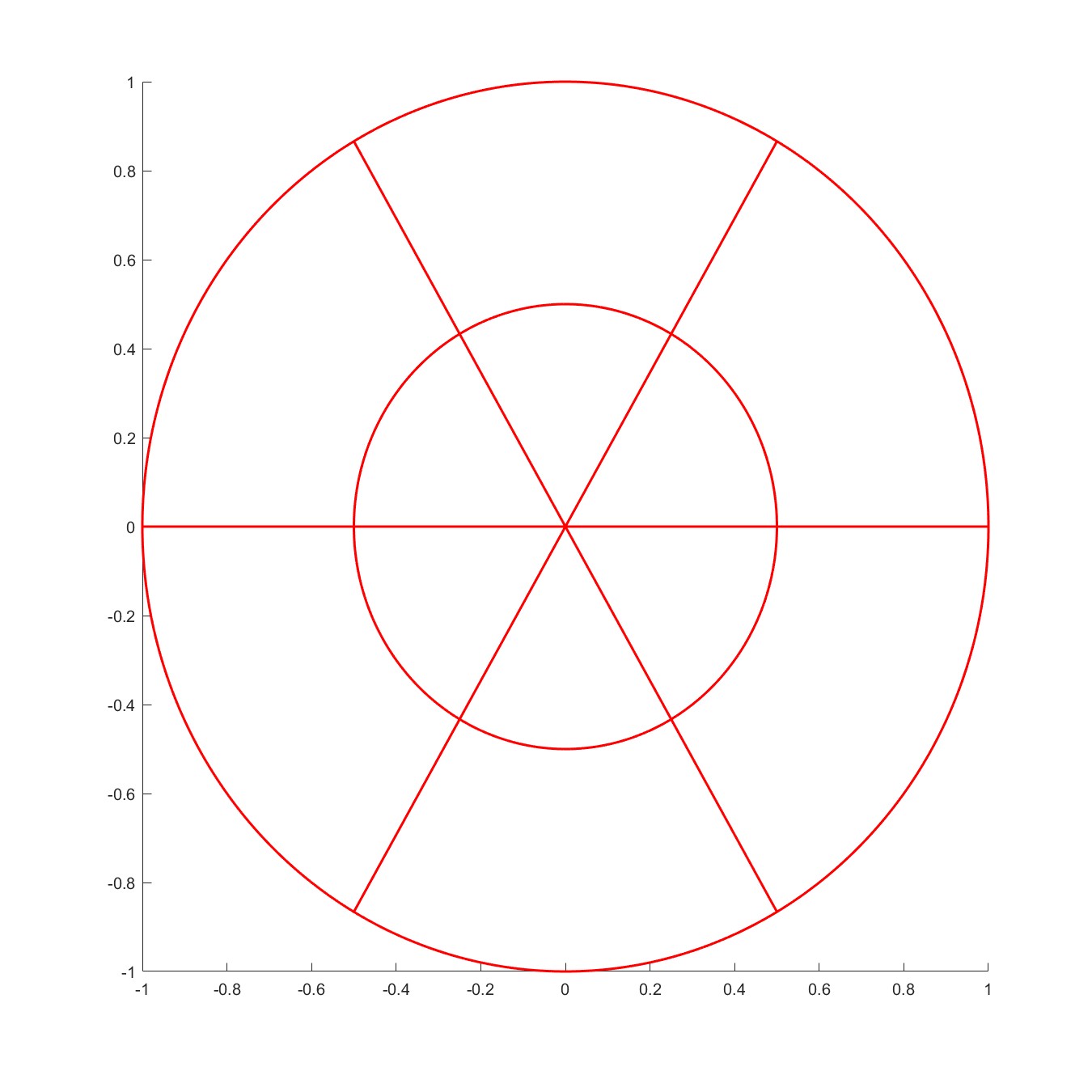}
 \vspace{-4mm}
 \caption{Block numerical ranges $W^{18}(\wt \cA)$  for $k\!=\!9$ in  Pro\-position~\ref{prop_HO_nestedCircles} with 9 holes
 and $W^7(\widehat \cA)$ for $k\!=\!2$, $r\!=\!3$ in Re\-mark \ref{rem:circleline} with $12$ holes.}
\end{figure}

\vspace{-3mm}

\begin{rem}
\label{rem:circleline}
The number of holes of a block numerical range of order $n$ may be further increased,
even when keeping  the dimension of each component $\cH_i$, $i\!=\!1,2,\dots,n$, restricted to at most $2$.   

For example, if in  Proposition~\ref{prop_HO_nestedCircles}, we add $r$ components $\C^2$ with $\cC\!:=\! {\rm diag} (1,-1) \!\in\! L(\C^2)$ and  \vspace{-1.5mm}consider
\[
 \widehat \cA \!:=\! {\rm diag} \, \left( \cA, \frac 12 \cA, \dots, \frac 1k\cA, \e^{\frac{2\pi \iu}{2r}} \cC, \dots, \e^{\frac{2\pi \iu r}{2r}} \cC \right) \in L\big((\C^2\oplus\C)^k \oplus (\C^2)^r\big) , 
 \vspace{-2mm}
\]
then the number of holes compared to $W^{2k}(\wt\cA)$ is multiplied by $2r$ so that $W^{2k+r}(\widehat \cA)$ has $2kr$ holes.
\end{rem}

\begin{proof}[Proof of Pro\-position~{\rm\ref{prop_HO_nestedCircles}}]
Since $\widetilde\cA$ is 
a diagonal $k\times k$ block matrix and $W^2(c\cA)\!$ $=\!c \,W^2(\cA)$, $c\!\in\!\C$, we \vspace{-1.75mm} have 
\begin{equation*}
    W^{2k}({\widetilde\cA}) \!=\! \bigcup_{\ell=1}^k W^2 \left(\frac{1}{\ell}{\cA}\right)
    \!=\! \bigcup_{\ell=1}^k \frac{1}{\ell} W^2\left({\cA}\right),
\vspace{-1.7mm}
\end{equation*}
and analogously for $\wt\cB$. Now Proposition \ref{prop_M_nestedBNR} yields the claims.
\end{proof}

The next proposition shows that the number of holes of a BNR of an $n\times n$ block matrix may grow quadratically in $n$ while keeping the dimensions of all components equal to $2$.

\begin{prop}
\label{prop:segments}
    For $n \in \N$ odd, $n \geq 3$, define 
    \begin{align*}
       & \cT_n \!:=\! \diag\left( T_1, \dots, T_n \right) \!\in\! L\big( ( \C^2 )^n \big), 
        \\[-3mm] \intertext{\vspace{-2mm} with}
        & T_j \!:=\! \I\,  \e^{2\I \frac{j \pi}n}
        \begin{pmatrix}
            1 \!+\! \I \cot \frac \pi{2n}  \!&\! 0 \\
            0 \!&\! 1 \!-\! \I  \cot \frac \pi{2n} 
        \end{pmatrix}\!,
        \ \  j \!=\! 1,2, \dots, n.
    \end{align*}
    Then, with respect to the decomposition $\C^{2n} \!=\! \left( \C^2 \right)^n$, the block numerical range of $\,\mathcal{T}_n$ is given \vspace{-2mm} by
    \begin{equation}\label{eq:bnr-segments}
        W^n\left( \cT_n \right) = \bigcup_{j=1}^n \I\, \e^{2\I \frac{j \pi}n} \left( 1 + \I \left[ - \cot \frac \pi{2n} ,  \cot \frac \pi{2n}  \right] \right)
\vspace{-1mm}        
    \end{equation}
    and hence $ W^n(\cT_n )$ has $\binom{n-1}{2}$ holes.
\end{prop}

\vspace{-6mm}
 
\begin{figure}[ht]
\centering
 \includegraphics[width=.5\linewidth]{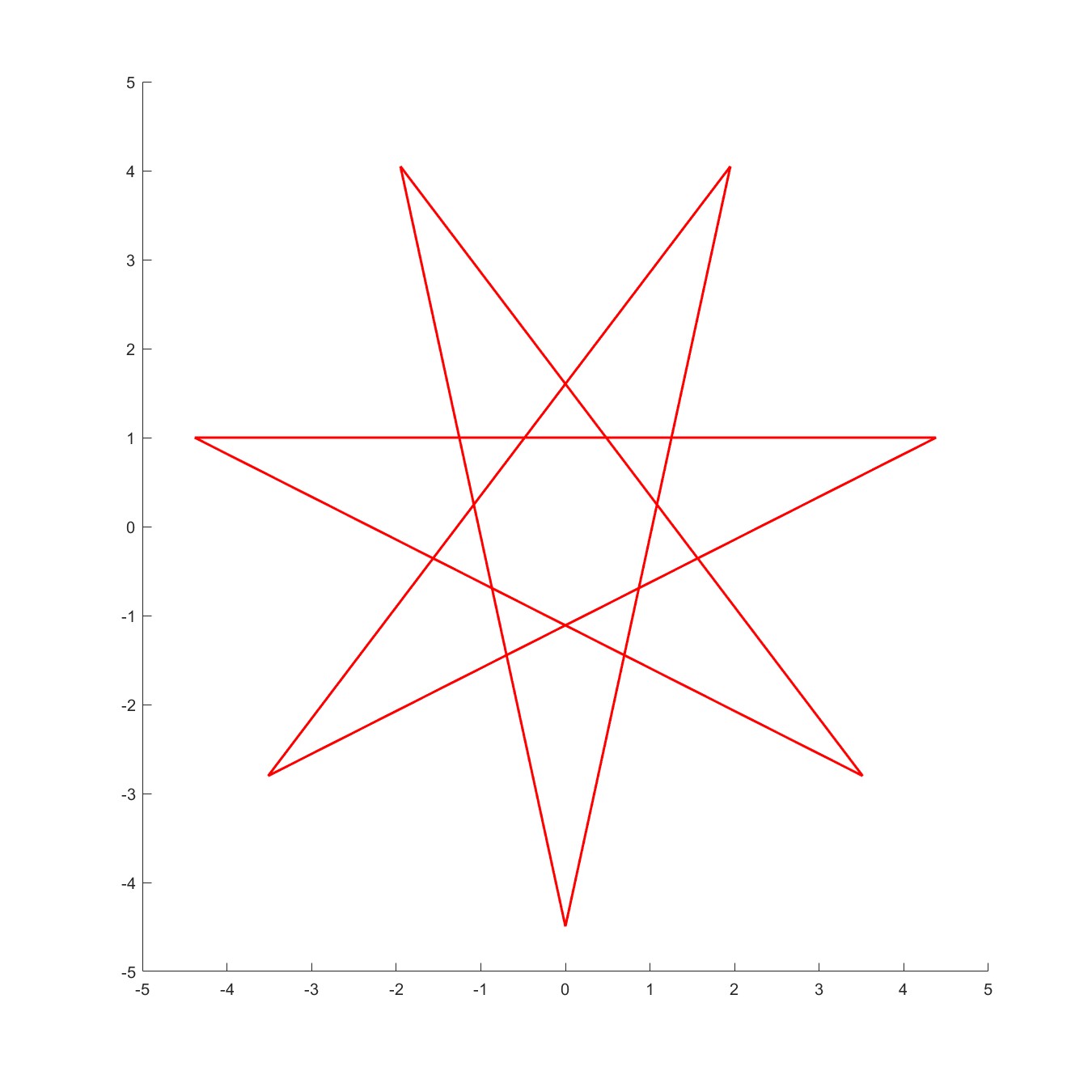}
\hspace{-5mm}
\includegraphics[width=.5\linewidth]{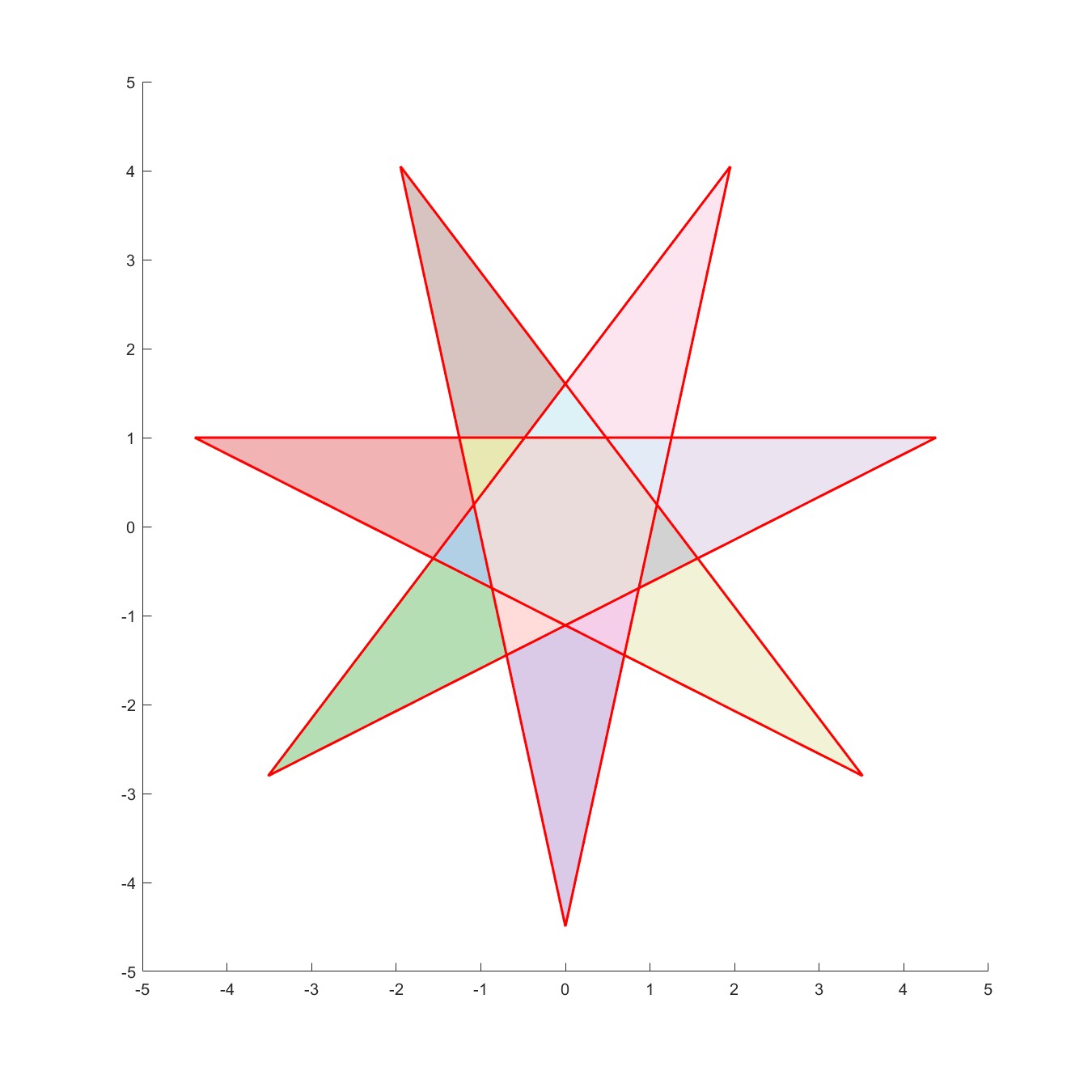}
\vspace{-5mm}
 \caption{Block numerical range $W^7(\cT_7)$ in  Pro\-position~\ref{prop:segments} with $\binom 62 \!=\! 15$ holes (left) and with holes coloured (right).}
\end{figure}
 
 \vspace{-2mm}
 
\begin{proof}[Proof of Proposition {\rm \ref{prop:segments}}.]
Since $T_j$ is normal, we have $W(T_j) \!=\! \conv \sigma(T_j) = $ $\I \e^{2\I j \pi / n} \left( 1 \!+\! \I \left[ - \cot \frac \pi{2n} ,  \cot \frac \pi{2n} \right] \right)=:\Sigma_j$, which is a segment, \pagebreak for $j\!=\!1,2,\dots,n$.  
Now  \eqref{eq:bnr-segments} follows because $\cT_n$ is block-diagonal \vspace{-1mm} and~so
    \begin{equation}
    \label{eq:Wnstar}
        W^n( \cT_n ) = \bigcup_{j=1}^n W\left( T_j \right) 
         = \bigcup_{j=1}^n  \I \e^{2\I \frac{j \pi}n} \left( 1 + \I \left[ - \cot \frac \pi{2n} ,  \cot \frac \pi{2n}  \right] \right).
    \end{equation}
      
It remains to count the holes of $ W^n(\cT_n) $. Since $n$ is odd, no pair of segments  in \eqref{eq:Wnstar} is parallel and thus each pair intersects in at most one point. More precisely, to determine $\Sigma_j\cap\Sigma_k$, setting $\delta_{jk} := \frac{2(k - j) \pi } n \, 
({\rm mod}\,2\pi) \in \left( -\pi, \pi \right) \setminus \{ 0 \}$, we have to find $s_{jk}, t_{jk} \in [- \cot \frac \pi{2n}, \cot \frac \pi{2n}]$ such that
    \begin{equation*}
        \e^{2\I \frac{j \pi } n} \left( 1 + \I s_{jk} \right) = \e^{2\I \frac{k \pi}  n} \left( 1 + \I t_{jk} \right)
        \ \iff \
        1 + \I s_{jk} = \e^{\I \delta_{jk}} \left( 1 + \I t_{jk} \right),
    \end{equation*}
    or, equivalently, if we take real and imaginary parts, 
    \begin{equation*}
        1 = \cos \delta_{jk} - t_{jk} \sin \delta_{jk},
        \quad
        s_{jk} = \sin \delta_{jk} + t_{jk} \cos \delta_{jk}.
    \end{equation*}
    Since $\sin \delta_{jk} \neq 0$, these equations have the unique solution $t_{jk} \!=\!-\tan \frac{\delta_{jk}}{2}$, $s_{jk} \!=\! \tan \frac{\delta_{jk}}{2}$. Since $n$ is odd, we have $\frac{|\delta_{jk}|}{2} \leq \frac{\pi}{2} \!-\! \frac{\pi}{2n}$ and \vspace{-1mm} thus
    \begin{equation}
    \label{eq:tan}
        \left| \tan \frac{\delta_{jk}}{2} \right|
        \leq \tan \left( \frac{\pi}{2} - \frac{\pi}{2n} \right)
        = \cot \frac{\pi}{2n}.
    \end{equation}
    Hence, for fixed $j\!\in\!\{1,2,\dots,n\}$, the segment $\Sigma_j$ intersects the other $n\!-\!1$ segments $\Sigma_k$, $k\!\in\!\{1,2,\dots,n\}\setminus \{j\}$, precisely in the $n\!-\!1$ distinct points
    \begin{equation}\label{eq:lambda}
        \lambda_{jk} := \I \e^{2\I j \pi / n} \left( 1 + \I \tan \frac{(k - j) \pi}{n} \right) = \lambda_{kj}, \quad k\!\in\!\{1,2,\dots,n\} \setminus \{ j \},
    \end{equation}%
and, since $\tan$ is bijective on $(-\frac \pi 2, \frac \pi 2)$, no three segments intersect in the same point.
   
Altogether,  $W(T_j)\cap W(T_k)=\Sigma_j \cap \Sigma_k = \{\la_{jk}\}$ for $j, k \in \{ 1,2, \dots, n \}$, $j \neq k$, all these 
$\sum_{\ell=1}^{n-1}\ell \!=\! \frac{n(n-1)}2= \binom{n}{2}$
intersection points $\lambda_{jk}$, $j, k \in \{ 1,2, \dots, n\}$, $j < k$, are pairwise distinct, the endpoints of all segments are the $\la_{jk}$ with $k\!-\!j\equiv\pm\frac{n-1}2\, (\mbox{mod}\,n)$, comp.\  \eqref{eq:tan}, and thus they divide each segment
into $n-2$ subsegments. 

 Hence $W^n( \cT_n )$ may be regarded as a plane graph whose vertices are all the intersection points $\la_{jk}$ and whose edges are the subsegments into which the $\la_{jk}$ divide the segments. This graph has $V\!=\binom{n}{2}$ vertices and $E\!=\!n(n\!-\!2)$ edges, it is connected since any two of the segments intersect, and its faces are the components of $\C \setminus W^n(\cT_n)$, i.e.\ the holes of   $W^n( \cT_n )$ plus the single unbounded component of $\C \setminus W^n(\cT_n)$. By Euler's formula, see \cite[Thm.~10.19]{BondyMurten08}, the number of faces of this graph is $E\!-\!V\!+\!2\!=n(n\!-\!2) \!-\! \binom{n}{2} +\! 2$
 and hence the number of holes of $W^n( \cT_n )$ is
    \begin{equation*}
        n(n\!-\!2) \!-\! \binom{n}{2} \!+\! 1
        = ( n \!-\! 1 )^2 \!-\! \frac{n ( n \!-\! 1)}{2}
        = \frac{( n \!-\! 1) ( n \!-\! 2)}{2}
        = \binom{n\!-\!1}{2}.
        \qedhere
    \end{equation*}
\end{proof}

\vspace{-2mm}

\begin{rem}
For even $n$, the construction in Proposition \ref{prop:segments} still gives a BNR for which the number of holes grows quadratically in $n$, but because then $\frac n2$ pairs of segments are parallel, the number of holes drops by the linear term~$\frac n2$. If one abandons symmetry, the construction of Proposition \ref{prop:segments}  may be modified to cover all $n\in\N$.
\end{rem}
While the previous propositions related the number of holes to the order of the block numerical range, the next proposition shows that already for the cubic numerical range (CNR), i.e.\ order $n=3$, the CNR of an  $l \times l $-matrix may have $l -1$ holes for  $l \ge 5$. 

In the sequel, for $j$, $\ell\!\in\!\N$, we denote by $0$ the zero operator in $L(\C^{j}\!,\C^\ell)$.

\begin{prop}
\label{prop_HO_holes}
Let $\cB \!\in\! L(\C^2\oplus\C)$ be  as in \eqref{eq_M_BO} and $m\!\in\!\N$, $m\!\ge\! 2$. Define
\begin{align*}
      {\mathcal D}_2&:=\! \begin{pmatrix} 
      -1 \!&\! \frac 12 \\   0  \!&\! 1
      \end{pmatrix}, \\ 
     \mathcal{D}_{m } \!&:=\! \mathrm{diag}\left(1, \mathrm{e}^\frac{2\pi\iu}{m }, \ldots, \mathrm{e}^\frac{2(m-1)\pi\iu}{m }\right) \!\in\! L\left(\C^{m }\right) \ \mbox{for } m \!>\!2, \\[-5mm]
\end{align*}
\vspace{-2mm}and
\begin{align}
\label{eq:Bn}
    \mathcal{B}_{m }:=
    \begin{cases}
    \left(\begin{array}{c | c }
                            	\mathcal{B} & 0 \\
                            	\hline 
                            	0 & {\mathcal D}_2
                               \end{array}\right)\in L(\C^2\oplus\C\oplus \C^2)
              & \mbox{for } m =2, \\[4mm]
     \left(\begin{array}{c | c}
                            	\mathcal{B} & 0 \\
                            	\hline 
                            	0 & \mathrm{e}^{\iu\pi/\sqrt{2}}\mathcal{D}_{m } \\
        \end{array}\right)\in L(\C^2\oplus\C\oplus \C^{m }) & \mbox{for } m >2.
      \end{cases}\\[-6mm]
       \nonumber 
\end{align}      
Then the cubic numerical range  $W^3(\cB_{m })$ of $\cB_{m }$ has $m +2$ holes.
\end{prop}

\begin{rem}
If, for $m \!>\!2$,  we omitted the factor $ \mathrm{e}^{\iu\pi/\sqrt{2}}\!$, the number of holes would differ for $m \!\equiv 0\, \mbox{mod} \,4$ and $m \not\equiv 0 \, \mbox{mod} \,4$.
\end{rem}

\vspace{-3mm}

\begin{figure}[ht]
\centering
\begin{subfigure}{.33\textwidth}
  \centering
  \includegraphics[width=.95\linewidth]{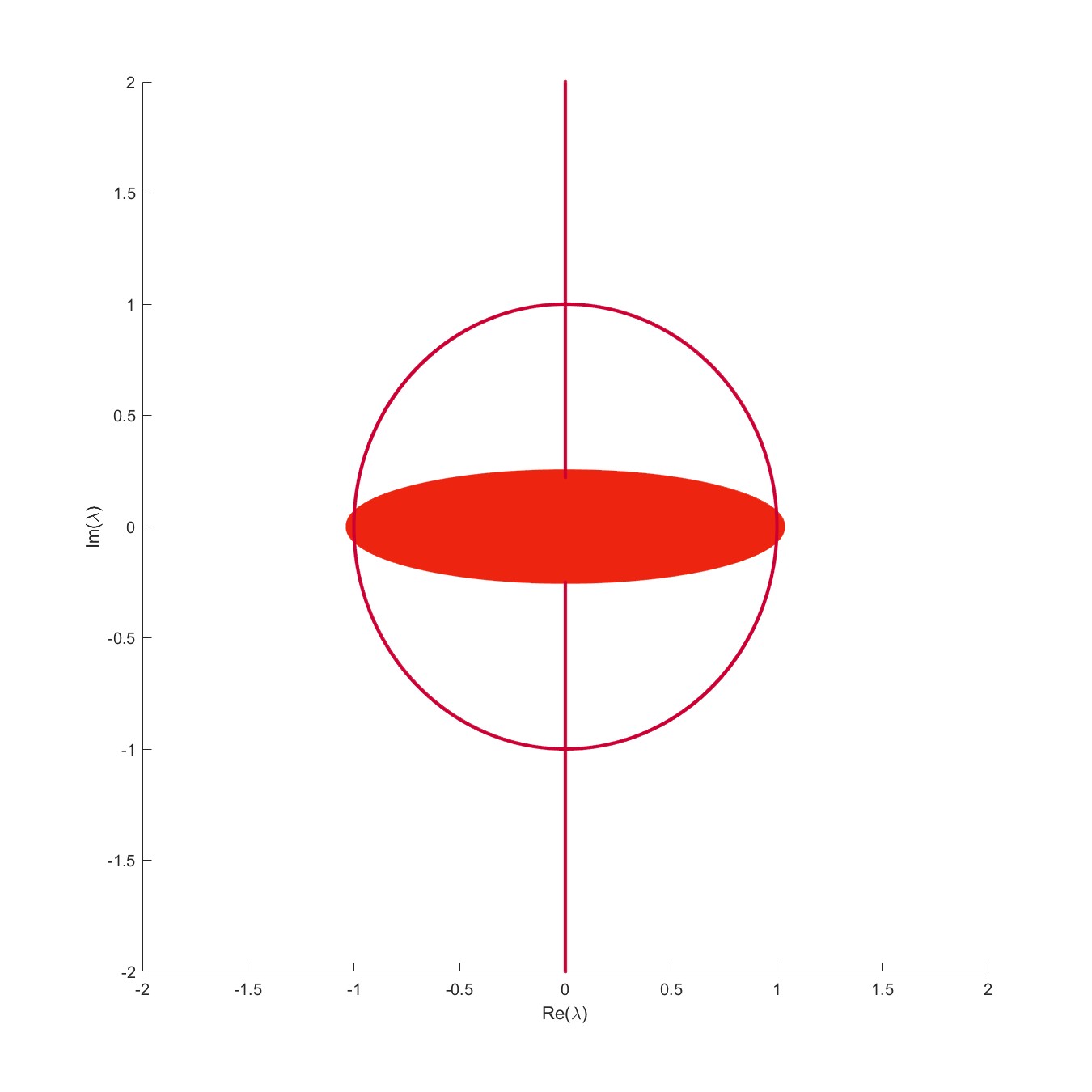}
\end{subfigure}%
\begin{subfigure}{.33\textwidth}
  \centering
  \includegraphics[width=.95\linewidth]{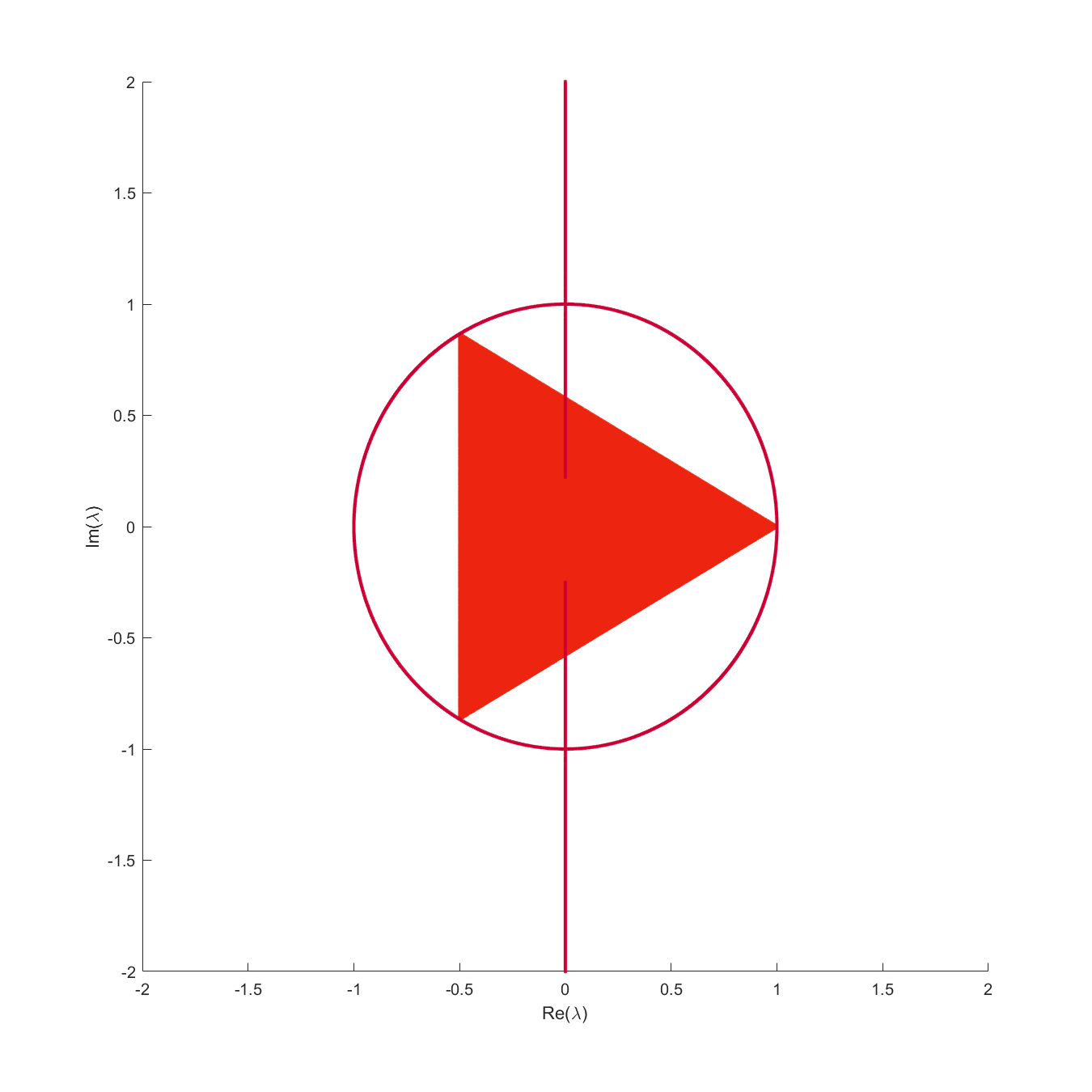}
\end{subfigure}
\begin{subfigure}{.33\textwidth}
  \centering
  \includegraphics[width=.95\linewidth]{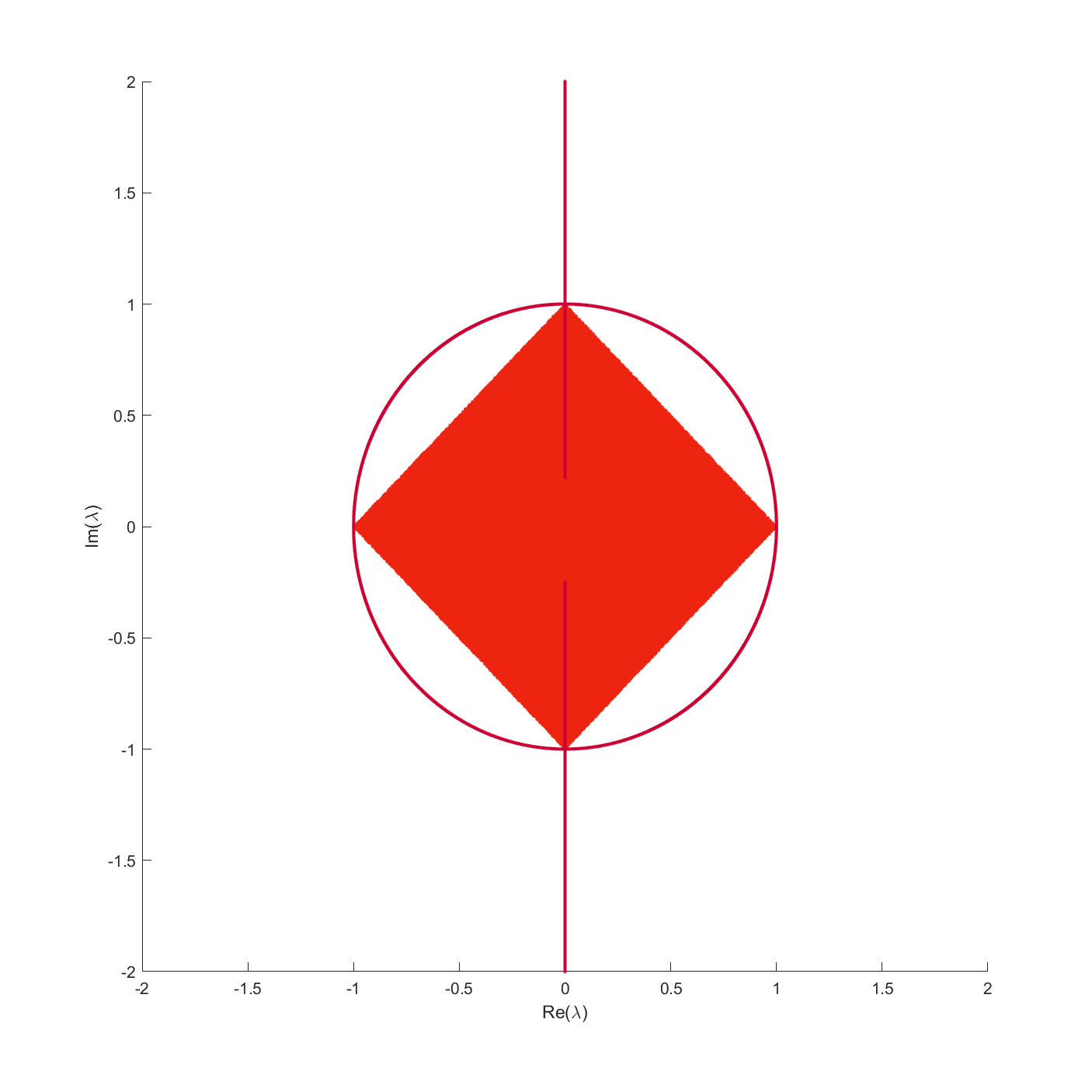}
\end{subfigure}
\begin{subfigure}{.33\textwidth}
  \centering
  \includegraphics[width=.95\linewidth]{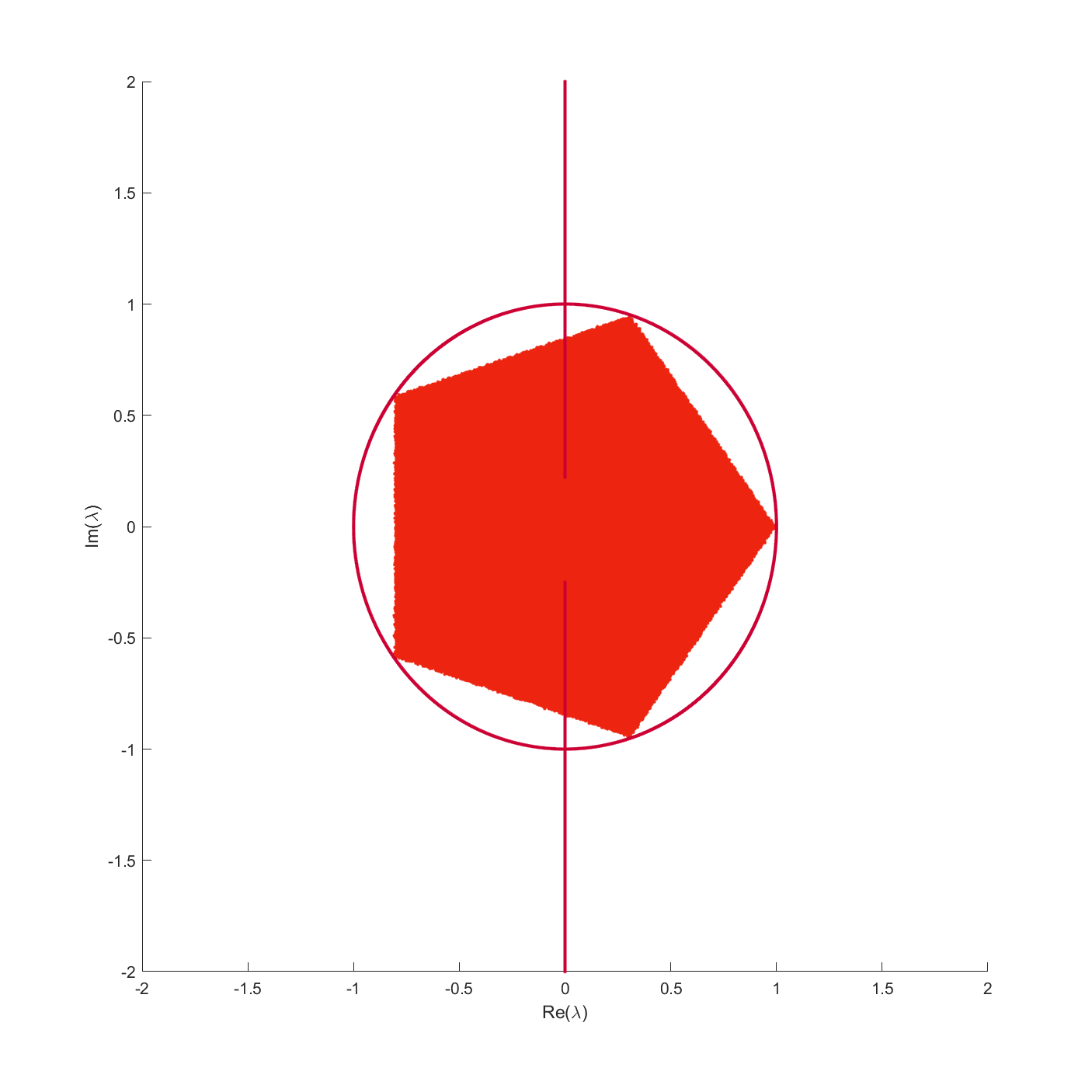}
\end{subfigure}
\begin{subfigure}{.33\textwidth}
  \centering
  \includegraphics[width=.95\linewidth]{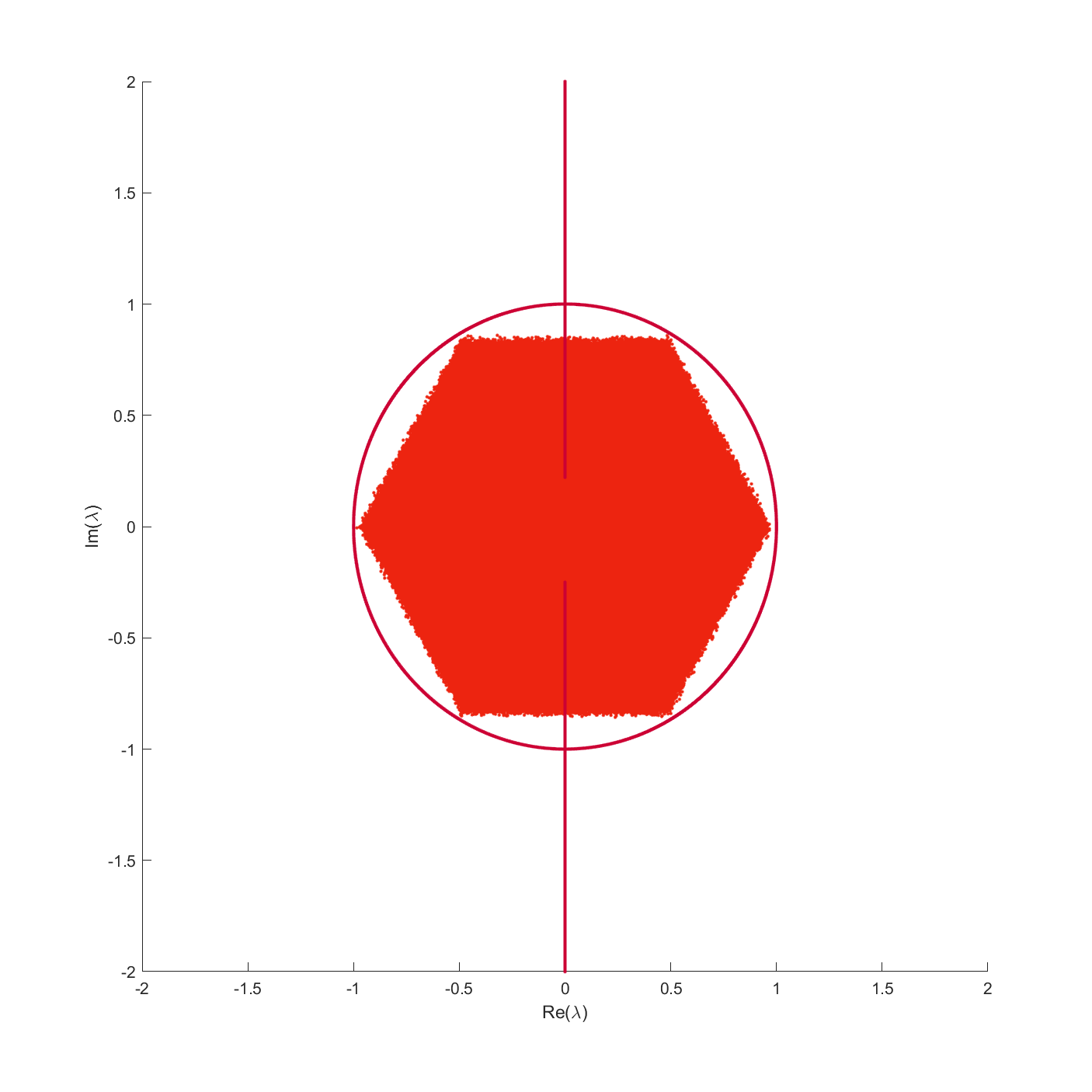}
\end{subfigure}
 \vspace{-1mm} 
\caption{Cubic numerical ranges $W^3(\cB_{m})$ of  the matrices $\mathcal{B}_{m}\!\in\!  L(\C^2\oplus\C\oplus \C^{m}) $ 
for $m\!=\!2,\ldots,6$ before rotation \vspace{-0.5mm}  by $\frac \pi {\sqrt{2}}$ with $W^2(\cB)$ in dark red  and $W(\cD_{m})$ in red.}
\label{fig_HO_holes}
\end{figure}

\begin{proof}[Proof of Proposition {\rm \ref{prop_HO_holes}}]
Using Proposition \ref{prop_M_nestedBNR} and the bound $\frac 18(19-3\sqrt{33})$ $ \!=\! \frac 18(19-\sqrt{297}) \!<\! \frac 18(19-\sqrt{289})\!=\! \frac 14$, we see that the QNR of $\cB$ satisfies
\begin{equation}
\label{eq:gap}
  S_1(0) \cup \iu \Big[-1,-\frac 14\Big] \cup \iu \Big[\frac 14,1\Big] \subset W^2(\cB). 
\end{equation}
On the other hand, the numerical range $W(\cD_2)$ of $\cD_2$ is a closed ellipse with foci $\pm 1$, major semi-axis $\frac{\sqrt{17}}4\!>\!1$ and minor semi-axis $\frac 14$. For $m >2$, the numerical range $W(\cD_{m })$ of $\cD_{m }$ is an $m $-gon inscribed into the unit circle, for which elementary geometry shows that the maximal distance of a point on the sides of $W(\cD_{m })$ to the unit circle is $1\!-\!\cos \frac \pi{m }\!\le\! 1 \!-\! \cos \frac \pi {3}\!=\! \frac 12$. Therefore the numerical ranges of $\cD_2$ and of  $\mathrm{e}^{\iu\pi/\sqrt{2}}\mathcal{D}_{m }$ for $m \!>\!2$ all cover the gap $\iu ( \!-\! \frac 14, \frac 14)$  between the two imaginary intervals in \eqref{eq:gap} 
and hence the smaller gap of $W^2(\cB)$ around $0$ on $\iu\R$. 

Since $\sqrt{2}$ is irrational, the multiplication with $\mathrm{e}^{\iu\pi/\sqrt{2}}$ for $m >2$ ensures that no corner of the rotated $m $-gon $W(\mathrm{e}^{\iu\pi/\sqrt{2}}\mathcal{D}_{m })$ lies at  $\pm \iu$ (which, without this factor, would happen if and only if $m \!\equiv 0\, \mbox{mod} \,4)$. This ensures that $2$ of the $m $ holes between the $m $-gon $W(\mathrm{e}^{\iu\pi/\sqrt{2}}\cD_m)$ and the unit circle $S_1(0)$ are cut into two pieces by   the two segments  $\iu[-1,-\frac 14]\cup \iu [\frac 14, 1]\subset W^2(\cB)$. 
For $m=2$, the ellipse $W(D_2)$ intersects the unit circle
in four points, giving rise to two holes above and below
the ellipse inside the unit circle. Each of these holes
is cut into two pieces by one of the two segments on the
imaginary axis in \eqref{eq:gap}. No additional holes arise
outside the unit circle.
Now the claim follows since $\cB_{m }$ is block-diagonal and hence
\[
  W^3(\cB_{m }) = \begin{cases}
  W^2(\cB) \cup W(\cD_2) & \mbox{for } m =2, \\
  W^2(\cB) \cup W(\mathrm{e}^{\iu\pi/\sqrt{2}}\cD_{m }) & \mbox{for } m >2.
  \end{cases}
\qedhere
\]
\end{proof}

\begin{rem}
An earlier version of Proposition \ref{prop_HO_holes} without the factor $ \mathrm{e}^{\iu\pi/\sqrt{2}}\!$ was established by  Dr.\ Axel Torshage in 2019 when he was a postdoc at the University of Bern. 
\end{rem}

The previous proposition shows that the number of holes of a cubic numerical range may grow linearly with the dimension of the underlying Hilbert space. Our final result proves that, in infinite-dimensional Hilbert spaces, the cubic numerical range may have \emph{infinitely} many holes. 


\begin{prop}
\label{prop_HO_infiniteHoles}
Let  $\cA \!\in\! L(\C^2\oplus\C)$ be  as in \eqref{eq_M_BO}  and define
\begin{equation*}
    \mathcal{D}_\infty := \mathrm{diag} \left(
    \e^{\iu \left (1- \frac 1{2^k} \right)\ 2 \pi} : k \in \N_0 \right) \in L( \ell^2(\N_0)).
\end{equation*}
Then,  in  the Hilbert space $\cH = \C^2\oplus\C\oplus \ell^2(\N_0)$,
the cubic numerical range of $\cA_\infty\! :=\!\mathrm{diag}(\cA, \mathcal{D}_\infty)$ is given by
\begin{equation*}
    W^3(\cA_\infty) = \{z\in\C:|z|=1\}\cup \mathrm{conv}  \left(
    \e^{\iu \left (1- \frac 1{2^k} \right) 2\pi} : k \in \N_0 \right)
\end{equation*}
and, hence, has infinitely many holes.
\end{prop}


\begin{proof}
The claim follows  from $W^3(\cA_\infty)\!=\!W^2(\cA)\cup W(\cD_\infty)$, Proposition \ref{prop_M_nestedBNR}  and the fact that $W(\cD_\infty)=
\ov{W(\cD_\infty)}\!=\! \mathrm{conv} \, \sigma(\cD_\infty)$.
The first equality holds because every spectral point
of $D_\infty$ is a diagonal entry and hence every finite
convex combination of spectral points is attained
by a finitely supported unit vector; the second equality follows
 since  $\cD_\infty$ is normal.
\end{proof}

\vspace{2mm}

\noindent
{\bf Funding/Acknowledgements.} 
The authors gratefully acknowledge the support of the Swiss Na\-tional Science Foundation, SNSF,  by the grants  no.\ $200021\_169104$ and $200021\_204788$. 

\vspace{2mm}

\noindent
{\bf Data Availability.} The manuscript has no associated data.

\vspace{3mm}

\noindent
{\bf Declarations.}

\vspace{2mm}

\noindent
{\bf Financial or non-financial interest:} The authors have no relevant financial or
non-financial interests to disclose.

\vspace{2mm}

\noindent
{\bf Publisher’s Note.} Springer Nature remains neutral with regard to jurisdictional claims 
in published maps and institutional affiliations.


\bibliography{refs}{}
\bibliographystyle{alpha-abbrv}

\end{document}